\documentclass[11pt]{article}
\usepackage[includehead, includefoot, heightrounded, left=0.8in, top=1.6cm, bottom=2.4cm, right=0.8in]{geometry}
\usepackage[svgnames, dvipsnames, usenames]{xcolor}

\usepackage{tikz}
\usepackage{tgpagella}
\usepackage{graphicx}
\usepackage{amsmath, amssymb, amsthm} 
\usepackage{mathtools} 
\usepackage{bbm} 
\newcommand{\mf}{\mathfrak}

\newcommand{\CC}{\mathbb{C}}
\newcommand{\EE}{\mathbb{E}}

\newcommand{\PP}{\mathbb{P}}

\newcommand{\ZZ}{\mathbb{Z}}

\numberwithin{equation}{section}

\usepackage[pdftitle={Super-lumping Markov chains}, pdfauthor={Andrew Lin},
colorlinks=true,linkcolor=NavyBlue,urlcolor=RoyalBlue,citecolor=PineGreen,bookmarks=true,bookmarksopen=true,bookmarksopenlevel=2,unicode=true,linktocpage]{hyperref}
\usepackage[capitalize, nameinlink]{cleveref}

\usepackage[nottoc,notlot,notlof]{tocbibind}

\newtheorem{theorem}{Theorem}[section]
\newtheorem{corollary}[theorem]{Corollary}

\newtheorem{fact}[theorem]{Fact}
\newtheorem{proposition}[theorem]{Proposition}
\newtheorem{lemma}[theorem]{Lemma}
\newtheorem{example}[theorem]{Example}
\newtheorem{definition}[theorem]{Definition}
\newtheorem*{remark}{Remark}

\title{Super-lumping Markov chains}
\author{\begin{tabular}{c} Andrew Lin\\ \small Department of Mathematics \\ [-3pt]\small Stanford University\end{tabular}
}
\date{}

\begin{document} 

\maketitle

\begin{abstract}
We study sequences of Markov chains on product spaces $\mf{X}^n$ (with $\mf{X}$ countable), such that the chain on $\mf{X}^n$ restricts to the chain on $\mf{X}^m$ when lumped to any $m$-subset of coordinates. Such constructions are closely related to Crane and Lalley's cut-and-paste partition chains, with the Burnside process on the hypertorus $C_k^n = \{0, 1, \cdots, k-1\}^n$ providing a particularly natural example. We describe such ``super-lumping'' chains via a mixture representation and establish some structural consequences. In particular, we give a concrete characterization of reversible super-lumping chains on $C_2^n$, and we show that the spectral analysis previously performed for the $C_2^n$-Burnside process generalizes to this setting. This yields good rates of convergence for the reversible ``weighted Burnside process,'' along with a family of natural Markov chains with the two-parameter Hahn polynomials as eigenvectors.
\end{abstract}

\tableofcontents

\section{Introduction}

This paper is motivated by a series of recent works \cite{diaconislinram1, diaconislinram2, fengpaguyo, nestoridisly} studying the binary Burnside process, a Markov chain with nice symmetry properties which is a special case of the general \textbf{Burnside process} algorithm. The last few years have seen various tools from combinatorics, analysis, and algebra employed to describe convergence of the binary Burnside process to stationarity in great detail; for example, these chains exhibit the cutoff phenomenon when convergence is measured in either total variation or chi-square distance, but the order of mixing is drastically different in the two metrics, and so are the tools used to study the problem. The purpose of this paper is to show that there is actually a \textit{more general theory} underlying the symmetries of this chain, and that the tools previously used to study one specific Markov chain actually apply in this more general setting.

To explain the story, we begin with a brief description of the binary Burnside process (with more context to come later in the introduction). This is a Markov chain on binary strings $C_2^n = \{0, 1\}^n$, where one step of the chain is described as follows. Let the permutation group $S_n$ act on $C_2^n$ by permuting the coordinates of the binary strings.
\begin{itemize}
    \item From $x \in C_2^n$, pick a uniform permutation $\sigma \in S_n$ which fixes $x$. (That is, pick independent uniform permutations among the coordinates where $x_i = 0$ and where $x_i = 1$, and concatenate them.)
    \item From $\sigma \in S_n$, pick a uniform $y \in C_2^n$ which is fixed by $\sigma$. (That is, assign either $0$ or $1$ to all coordinates of a cycle of $\sigma$, independently and uniformly for each cycle.)
\end{itemize}

A Markov chain of this form can be constructed for any finite group acting on any finite set. More about this general Burnside process is discussed in \cref{backgroundsection}, but what matters for us is that this is a Markov chain whose stationary distribution is uniform on the \textit{orbits} of the group action (in this case, $\{x \in C_2^n: |x| = i\}$ where $|x|$ denotes the number of ones in $x$), rather than uniform on the \textit{elements} of the set. Furthermore, the non-local updates and highly symmetric dynamics often cause this chain to (empirically) mix much more rapidly than more ``local'' Markov chains, and so the Burnside process is often an efficient algorithm for approximately sampling uniform orbits.

Proving that the Burnside process mixes rapidly is difficult in almost all substantial examples, but the binary Burnside process is a toy example where significant progress has been made. We will describe many of the ideas later on in the paper, but the key structural observation is the following (\cite[Proposition 3.3]{diaconislinram1}): if the binary Burnside process on $C_2^n$ is restricted (lumped) to any size-$m$ subset of its coordinates, the result is again a Markov chain, specifically the binary Burnside process on $C_2^m$. 

That fact has been essential to the analysis of the chain in various ways. For example, \cite{diaconislinram1} uses it to construct an eigenvector basis for the transition kernel, leading to spectral upper and lower bounds. Meanwhile, \cite{fengpaguyo} (and other papers) observe that one step of the Burnside process can be alternatively described as first sampling a random two-state Markov chain $\begin{bmatrix} 1-p & p \\ 1-q & q \end{bmatrix}$ from a certain distribution, and then evolving each coordinate independently via that common matrix. (This connects their work to the ``cut-and-paste'' chains described in \cite{cranelalley}, giving a proof of total-variation cutoff.) And \cite{nestoridisly} construct a (continuous) limiting model which approximates the discrete chain for large $n$, in which the limiting objects actually correspond to the random $p, q$ mentioned above; this yields a Gaussian limit profile.

The point is that all of this structure has been developed primarily for the binary Burnside process (or certain particular deformations of it), but the key underlying ``lumping'' property is much more general. The following definition will be our main object of study in this paper:

\begin{definition}
Let $\mf{X}$ be a (finite or) countable state space. An infinite sequence of Markov chains $\{K_n\}$ on $\mf{X}^n$ has the \textbf{super-lumping property} if for any $m \le n$, any size-$m$ subset $S$ of $[n]$, and any $x, y \in \mf{X}^n$, we have
\[
    K_m(x_S, y_S) = \sum_{\substack{z \in \mf{X}^n \\ z_S = y_S}} K_n(x, z),
\]
where $x_S$ is the string $x$ restricted to the coordinate set $S$. That is, $K_n$ strongly lumps to any subset of its coordinates, and the resulting Markov chain is always $K_m$.
\end{definition}

\subsection{Main results}

Our first result is a ``de Finetti''-type representation for all super-lumping Markov chains:

\begin{theorem}\label{superlumpingmixture}
Let $\{K_n\}$ be a sequence of super-lumping Markov chains. Then there is some measure $\nu$ on the set of Markov chains on $\mf{X}$, which we can identify with row-stochastic matrices $M$ on $\mf{X}$, such that
\[
    K_n = \int M^{\otimes n} d\nu(M) \quad \text{for all }n
\]
(more explicitly, $K_n(x, y) = \int \prod_{i=1}^n M(x_i, y_i) d\nu(M)$). Probabilistically, this says that one step of $K_n$ can be performed by a two-step process: sample a transition kernel $M$ on $\mf{X}$ according to $\nu$, and then independently evolve each coordinate of $\mf{X}^n$ using $M$.

In particular, this implies that $K_n$ automatically commutes with the coordinate-permutation action of $S_n$; that is, $K_n(\sigma(x), \sigma(y)) = K_n(x, y)$ for all $x, y \in \mf{X}^n$.
\end{theorem}

We will prove this result, show that the super-lumping condition is both necessary and sufficient, and give some natural examples, in \cref{mixturesection}. In particular, we define the \textbf{weighted Burnside process} on $C_k^n$, which is a deformation of the usual Burnside process on $C_k^n$ but with certain weights assigned to the permutation and coordinate assignments.

\medskip

For our other results, we'll specialize to the binary case. Much like the binary Burnside process is fully diagonalizable using discrete Chebyshev polynomials, spectral information can be extracted more generally from the mixture representation, particularly in the reversible case. 

We describe the high-level ideas here while minimizing notation as much as possible. In the case $|\mf{X}| = 2$, we can restate \cref{superlumpingmixture} more concretely as saying that
\[
    K_n = \int_{[0, 1]^2} \begin{bmatrix} 1-p & p \\ 1-q & q \end{bmatrix}^{\otimes n} d\nu(p, q),
\]
where $\nu$ is a probability measure on the unit square $[0, 1]^2$. In fact (taking $k = 2$ and $\alpha = 1$ in \cite[Example 1.7]{crane}), we can describe this measure explicitly for binary Burnside: $p, q$ are independent arcsine random variables each with density $\frac{1}{\pi\sqrt{x(1-x)}}$.

\begin{theorem}[Informal statement]\label{spectralbinarythm}
Let $\{K_n\}$ be a sequence of super-lumping Markov chains on the hypercubes $C_2^n$, with corresponding mixture distribution $\nu$. Then for each $n$, the eigenvalues of $K_n$ are given by
\[
    \lambda_k = \EE_{\nu}[(q-p)^k] \quad \text{with multiplicity }\binom{n}{k}.
\]
Furthermore, if the $K_n$ are reversible with everywhere-positive stationary distribution, then there is an explicit basis of orthonormal right eigenvectors in terms of the stationary distribution of $K_n$.

In particular, consider the weighted binary Burnside process. Varying the weights in a particular way, we obtain a natural family of Markov chains whose eigenvectors are the two-parameter Hahn polynomials. Furthermore, all such chains have the same $\ell^2$-mixing behavior: from some states, order $\frac{n}{\log n}$ steps are necessary and sufficient for chi-square convergence to stationarity, while from others, a constant number of steps suffice.
\end{theorem}

More precise statements, along with a detailed exposition of the spectral analysis, can be found in \cref{spectralsection}. The weighted binary Burnside construction here answers a question of Diaconis and Zhong \cite{diaconiszhong}, who constructed and diagonalized a one-parameter deformation of the binary Burnside process with the symmetric ($\alpha = \beta$) Hahn polynomials as eigenvectors, and posed the question of whether a further deformation yields general $(\alpha, \beta)$ polynomials. The precise construction is detailed in \cref{weightedburnsideeigenvectors}.

We stress that while many core ideas of this section come from previous work on the binary Burnside process, the techniques are generalized and often simplified here. For example, Schur--Weyl duality is used to convert an initial basis of eigenvectors to an orthonormal one, but the proofs we present here require less computation than in the original arguments in \cite{diaconislinram2}, and an additional ``orthogonalization'' step is required in general.

\medskip

Finally, we show that reversibility is in fact a very rigid condition for super-lumping chains. In particular, reversibility not only provides a full basis of eigenvectors in terms of the stationary distribution, but actually significantly constrains what that stationary distribution can be (outside of very specific dynamics). Our last main result spells out the different cases that can occur, in terms of both the stationary distribution $\pi_n$ and the mixture distribution $\nu$:

\begin{theorem}\label{reversiblec2ncharacterization}
Suppose $\{K_n\}$ is a sequence of super-lumping reversible Markov chains on $C_2^n$ with respect to $\pi_n$ (possibly with zero masses). Let $\nu$ be the corresponding mixture distribution on $[0, 1]^2$. Then at least one of the following must be true:
\begin{enumerate}
    \item The support of $\nu$ is contained in the set 
    \[
        \{(0, 1)\} \cup \{(1, 0)\} \cup \{(r, r): r \in [0, 1]\}.
    \]
    Furthermore, if there is positive mass both at $(1, 0)$ and on the diagonal, then either $r$ is supported on $\{0, 1\}$ or $r \stackrel{d}{=} 1-r$.
    \item There is $s \in [0, 1]$  such that for each $n$, the stationary distribution of $K_n$ on $C_2^n$ is 
    \[
        \pi_n(x) = s^{|x|}(1-s)^{n-|x|}.
    \]
    That is, lumped to levels, the stationary distribution on $\{0, 1, \cdots, n\}$ is binomial.
    \begin{itemize}
        \item In this case, the support of $\nu$ is contained in the line segment 
        \[
            L_s = \{(p, q) \in [0, 1]^2: p(1-s) + qs = s\}.
        \]
    \end{itemize}
    \item There are $\alpha, \beta > 0$ such that for each $n$, the stationary distribution of $K_n$ on $C_2^n$ is 
    \[
        \pi_n(x) = \dfrac{B(\alpha + |x|, \beta + n - |x|)}{B(\alpha, \beta)}
    \]
    for $B(\cdot, \cdot)$ the beta function. That is, lumped to levels, the stationary distribution on $\{0, 1, \cdots, n\}$ is beta-binomial.
    \begin{itemize}
        \item In this case, $\nu$ is a mixture of the probability measures $\{\nu_{\theta, \alpha, \beta}: \theta \in [0, \infty]\}$, which are certain (explicit) measures on the curves
        \[
            C_\theta = \{(p, q) \in [0, 1]^2: (1-p)q = \theta (1-q) p\}
        \]
        (and similarly $C_{\infty} = \{(p, q) \in [0, 1]^2: (1-q)p = 0\}$).
    \end{itemize}
\end{enumerate}
And conversely, each of the specified $\nu$s defines a reversible Markov chain (with respect to the given $\pi_n$s in cases (2) and (3), and with respect to some law in case (1)).
\end{theorem}

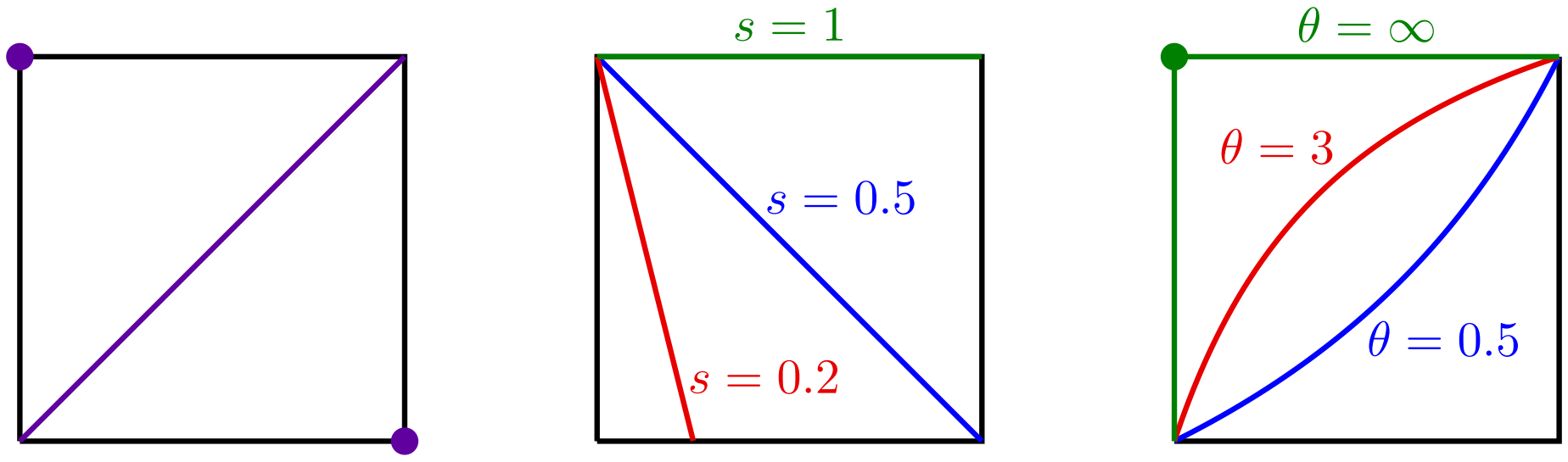
\begin{figure}[h]
    \centering
    \begin{tikzpicture}
    \begin{scope}[shift={(0, 0)}]
    \draw[very thick] (0, 0) -| (3, 3) -| (0, 0);
    \draw[very thick, purple!50!blue] (0, 0) -- (3, 3);
    \draw[purple!50!blue, fill=purple!50!blue] (0, 3) circle(0.1cm);
    \draw[purple!50!blue, fill=purple!50!blue] (3, 0) circle(0.1cm);
    \end{scope}

    \begin{scope}[shift={(4.5, 0)}]
    \draw[very thick] (0, 0) -| (3, 3) -| (0, 0);
    \draw[very thick, blue, domain=0:3, samples=100] plot (\x, 3 - \x);
    \node[blue] at (1.9, 1.9) {$s = 0.5$};
    \draw[very thick, red!90!black, domain=0:0.75, samples=100] plot (\x, 3 - 4*\x);
    \node[red!90!black] at (1.3, 0.5) {$s = 0.2$};
    \draw[very thick, green!50!black, domain=0:3, samples=100] plot (\x, 3);
    \node[green!50!black] at (1.5, 3.25) {$s = 1$};
    \end{scope}

    \begin{scope}[shift={(9, 0)}]
    \draw[very thick] (0, 0) -| (3, 3);
    \draw[very thick, blue, domain=0:3, samples=100] plot (\x, {0.5 * \x /(1 - \x/6)});
    \node[blue] at (2.1, 0.8) {$\theta = 0.5$};
    \draw[very thick, red!90!black, domain=0:3, samples=100] plot (\x, {3*(3*(\x/3))/(2*(\x/3)+1)});
    \node[red!90!black] at (0.8, 2.3) {$\theta = 3$};
    \draw[very thick, green!50!black] (0, 0) |- (3, 3);
    \node[green!50!black] at (1.5, 3.25) {$\theta = \infty$};
    \draw[green!50!black, fill=green!50!black] (0, 3) circle(0.1cm);
    \end{scope}
    
    \end{tikzpicture}
    \caption{An illustration of relevant subsets of $[0, 1]^2$ in \cref{reversiblec2ncharacterization}. \textbf{Left}: the allowed support for $\nu$ in case (1). \textbf{Middle}: the line segments $L_s$ in case (2) for three values of $s$; recall that $\nu$ must be supported on a \textit{particular} $L_s$. \textbf{Right}: the curves $C_\theta$ in case (3) for three values of $\theta$; recall that $\nu$ can be a \textit{mixture} of $\nu_{\theta, \alpha, \beta}$s, but each $\nu_{\theta, \alpha, \beta}$ is a \textit{particular} distribution supported on a particular $C_\theta$ depending on $\alpha$ and $\beta$. In particular, $\nu_{0.5, \alpha, \beta}$ and $\nu_{3, \alpha, \beta}$ are absolutely continuous with respect to Lebesgue measure on $C_{0.5}$ and $C_3$, while $\nu_{\infty, \alpha, \beta}$ is a point mass at $(0, 1)$.}
    \label{fig:unitsquare}
\end{figure}

Case (1) above corresponds to a ``degenerate'' case where in each step of the chain, the binary string either does not change, or all coordinates are flipped, or all coordinates are uniformly resampled with a common Bernoulli parameter $r$. And natural examples for the other two cases can be explicitly constructed: Case (2) occurs if $K_n$ is a tensor product of independent coordinate chains, and case (3) occurs for the weighted binary Burnside process (specifically choosing the weights so that $c_{10} + c_{11} = \alpha$, $c_{00} + c_{01} = \beta$, and $c_{01} = c_{10}$ for reversibility -- much more will be said about this in \cref{superlumpedexamples} and \cref{weightedsubsection}). See \cref{fig:unitsquare} for a helpful illustration.

This last main result is proven in \cref{characterizationsection}. After this, \cref{commentssection} concludes the paper with some further remarks and connections.

\subsection{Background and previous work}\label{backgroundsection}

The notion of super-lumping, phrased slightly differently, was discovered in the analysis of the binary Burnside process. Feng and Paguyo \cite{fengpaguyo} then observed the connection to Crane and Lalley's work on cut-and-paste Markov chains \cite{cranelalley, crane}. Those papers also describe the fundamental idea of ``sampling a matrix $M$ and then evolving coordinates independently according to $M$,'' and they provide a general argument which proves cutoff in total-variation under some regularity assumptions, as well as characterizing the Markov processes in discrete and continuous time. In fact, the one-parameter ``twisted Burnside'' process appears in \cite[Example 1.7]{crane}, along with the computation of the mixture distribution. Our primary contributions in this paper are to frame some of these results from a different perspective (using sequences of finite chains and tensor matrices), allow $\mf{X}$ to be countable instead of just finite, provide a more comprehensive set of examples (see \cref{superlumpedexamples}), and most importantly, characterize and analyze the binary reversible case using the more modern tools developed from recent analysis of binary Burnside (in \cref{spectralsection} and \cref{characterizationsection}). 

As described at the start of the paper, the Burnside process (originally introduced and studied in \cite{jerrum, goldbergjerrum}) is a Markov chain constructed for a general finite group $G$ acting on a finite set $\mf{X}$, which can be thought of as random walk on the bipartite graph $\mf{X} \cup G$ with $(x, g)$ an edge if and only if $x$ is fixed by $g$ under the group action. Such a chain has stationary distribution uniform on the orbits, which can be useful for approximate sampling of combinatorial structures such as integer partitions and unlabeled trees; for a brief literature review in this direction, see \cite[Section 2.4]{diaconislinram1}.

Such Markov chains tend to have various symmetries that can be exploited for analysis, with the ``super-lumping'' we describe here being only one of them. (See \cite{boydsymmetry} for a discussion of how symmetry affects eigenvalue multiplicities, or \cite{lumping} for examples coming from algebraic constructions.) For the Burnside process in particular, the Markov chain can always be lumped to a Markov chain on the orbit space, which typically has far fewer elements than the original state space. Running the chain on this orbit space has empirically produced substantial speedups (for example \cite{contingency}), and much of the earlier analysis for the Burnside process on $C_k^n$ has indeed come from the ``count'' orbit chain (see in particular \cite{boseeinstein, diaconiszhong}). Our work will make use of both the super-lumping and orbit symmetries, particularly in \cref{spectralsection} to get explicit eigenvector bases.

\section*{Acknowledgements and AI usage}

The author thanks Persi Diaconis, Arun Ram, Ferenc Balogh, and Evita Nestoridi, as well as various attendees of the July 2026 Simons Math Summer Workshop ``Algebraic Methods in Probability,'' for helpful discussions and ideas. Most notably, the author was made aware of the mixture representation for the binary Burnside process through an initial proof of \cite[Proposition 6.3]{diaconislinram2} by Ferenc Balogh, and many ideas in the initial framing of super-lumping under ``partial exchangeability'' come from helpful discussions with Persi Diaconis. This work was partially supported by the NSF under Grant No. DGE-2146755.

\medskip

AI tools provided substantial assistance in various parts of this paper. In particular, the ideas of \cref{reversiblec2ncharacterization} come from prompting an LLM to find such a characterization (and subsequent ``conversations'' to push the result further), and some improvements and corrections in the statements and proofs of \cref{superlumpingmixture} and \cref{spectralbinarythm} are also due to AI. However, the exposition in this paper is fully due to the author, and no AI tools were used to directly edit the manuscript. This paper was written while large language models could efficiently solve many problems (much faster than the author!), but where proper understanding and communication were still most productive through subsequent human refinement and conceptual explanation of the ideas. 

\section{Proof of \cref{superlumpingmixture} and basic examples}\label{mixturesection}

This section explains the mixture representation for super-lumping chains (primarily via de Finetti's theorem and exchangeability, but also with an alternate perspective via \textit{partial exchangeability}) and gives a few natural examples. In particular, we describe the weighted Burnside process, a further generalization of the ``twisted Burnside process'' on $C_k^n$ analyzed in \cite{diaconiszhong, fengpaguyo}.

\subsection{Proof of the mixture representation}

Recall that de Finetti's theorem says that an infinite sequence of exchangeable random variables is always ``conditionally iid,'' meaning that there is a distribution $\nu(dm)$ on probability measures such that conditional on $m$, the random variables are iid draws from $m$. Ryll-Nardzewski further strengthened this result by showing that it is sufficient to only require \textbf{contractibility} of the random variables, meaning that instead of requiring $(X_1, X_2, \cdots)$ to be invariant under finite permutations of the variables, we only require invariance under increasing subsequences $(X_{n_1}, X_{n_2}, \cdots)$. (See \cite[Theorem 1.1]{kallenberg} and the surrounding discussion for more details.) We use this stronger result to get $S_n$-invariance of the Markov chains $K_n$ without needing to assume it at the start.

\begin{proof}[Proof of \cref{superlumpingmixture}]
Let $\pi$ be any probability measure on $\mf{X}$ with full support (recalling that $\mf{X}$ is countable). For each $n$, we can define the finite sequence of random variables $(X_i, Y_i)_{1 \le i \le n}$ (valued in $(\mf{X}^2)^n$) by sampling the $X_i$ iid from $\pi$ and then sampling the $Y_i$ from the transition kernel $K_n((X_1, \cdots, X_n), \cdot)$. By the super-lumping property, these sequences are consistent for all $n$, since the distribution of any subset of the $Y_i$s depends only on the values of the corresponding $X_i$s. Thus by Kolmogorov extension we get an infinite sequence $(X_i, Y_i)_{i \ge 1}$, and again by the super-lumping property, this infinite sequence is contractible.

Thus by de Finetti / Ryll-Nardzewski's theorem (\cite[Theorem 1.1]{kallenberg}), there is some distribution $\nu(dQ)$ on the set of probability measures on $\mf{X}^2$, such that conditional on $Q$, each $(X_i, Y_i)$ is iid sampled from $Q$. Existence and uniqueness (\cite[Proposition 1.4(i)]{kallenberg}) also tell us that $Q$ is almost surely the asymptotic empirical distribution of the $(X_i, Y_i)$s. But for each $x \in \mf{X}$, we must have marginals $\sum_{y \in \mf{X}} Q(x, y) = \pi(x)$ by the strong law of large numbers, since the $X_i$s are originally sampled iid and each with probability $\pi(x) > 0$ to be $x$. Thus we can define the (random) row-stochastic matrix
\[
    M(x, y) = \frac{Q(x, y)}{\pi(x)}
\]
and also denote the resulting probability measure on $M$ by $\nu$. Restricting to the first $n$ coordinates then indeed yields, for any fixed $X_i$,
\[
    \PP((Y_1, \cdots, Y_n) | (X_1, \cdots, X_n)) = \frac{\PP((X_i, Y_i)_{1 \le i \le n}}{\PP((X_i)_{1 \le i \le n})} = \frac{\EE_{\nu}\left[\prod_{i=1}^n Q(X_i, Y_i)\right]}{\prod_{i=1}^n \pi(X_i)} = \EE_{\nu}\left[\prod_{i=1}^n M(X_i, Y_i)\right],
\]
which is exactly the desired statement $K_n = \int M^{\otimes n} d\nu(M)$. And this mixture representation indeed implies that $K_n(\sigma(x), \sigma(y)) = K_n(x, y)$, since the matrix $M$ is sampled independently of the $x_i$s and so the transition probabilities depend only on the counts of each element of $\mf{X}^2$ among the $(x_i, y_i)$s.
\end{proof}

Observe that for any row-stochastic $M$, the Markov chains $M^{\otimes n}$ are always a sequence of super-lumping Markov chains on $\mf{X}^n$, since then the dynamics on any subset of coordinates is exactly $M^{\otimes m}$; the same is true for any mixture as well. Furthermore, we do in fact need an \textit{infinite} sequence of such chains -- just like finite exchangeable sequences need not be exactly mixtures of iid random variables \cite{finiteexchangeability}, the same is true for Markov chains. We can even use essentially the same counterexample -- if we have the Markov chain on $C_2^2$ given by
\[
    K_2(x, y) = \begin{cases} \frac{1}{2}, & \text{if }y = (1, 0) \text{ or } (0, 1), \\ 0, & \text{otherwise}, \end{cases}
\]
then the chain lumps to the same Markov chain $K_1$ on either coordinate, but it cannot be written as a $\nu$-mixture of matrices of the form $\begin{bmatrix} 1 - p & p \\ 1 - q & q \end{bmatrix}^{\otimes 2}$ since we would need both $p^2$ and $(1-p)^2$ to be zero $\nu$-almost surely. In other words, the condition of super-lumping is indeed the correct ``necessary and sufficient'' notion to consider here.

\begin{remark}\label{partialexchangeabilityremark}
In discussions with Persi Diaconis, the appearance of the ``mixture-of-tensors'' representation for $K_n$ was initially understood in the language of \textbf{partial exchangeability} (see \cite[Theorem 1.1]{partialexchangeability} or \cite[Section 3]{aldousexchangeability} for a more thorough treatment). In words, suppose we have a sequence of random variables ($X_{ij}$), each of a particular type $j$, and the distribution is invariant under finite permutations within each type. Then the distribution of the variables is specified by first sampling a random distribution $m_j$ for each type $j$ (possibly coupled), and then iid sampling each variable of type $j$ from $m_j$. (Partial exchangeability is also equivalent to ``partial spreadability'' \cite[Proposition 3.2]{fortini}, in the sense that it suffices to show invariance under subsequences within each type.)

This leads to an alternate proof of \cref{superlumpingmixture} in which we begin with a fixed $x$ rather than sampling from $\pi$, which also provides an instructive perspective. For example, if $\mf{X} = \{1, 2, \cdots, k\}$ is finite, then we can consider the distributions
\[
    K_{kn}\left(\left(\underbrace{1, 2, \cdots, k, 1, 2, \cdots, k, \cdots, 1, 2, \cdots, k}_{n \text{ repetitions}}\right), \cdot\right),
\]
which are consistent across all $n$. Therefore super-lumping and Ryll-Nardzewski yield invariance of this distribution when we arbitrarily permute the $n$ groups of $(1, 2, \cdots, k)$. But now for any string $x \in \mf{X}^n$, we can lump to $K_n(x, \cdot)$ by applying the super-lumping condition to whichever coordinate has $x_1$ among the first $k$, whichever coordinate has $x_2$ among the next $k$, and so on, and this can be done after permuting the groups. Thus $K_n(\sigma(x), \sigma(y)) = K_n(x, y)$ for all $x, y, \sigma$.

So now we can form a partially exchangeable sequence $(Y_{11}, Y_{12}, \cdots, Y_{1k}, Y_{21}, Y_{22}, \dots, Y_{2k}, \cdots)$ where the type of $Y$ is the value of $X$ in the corresponding coordinate. The super-lumping condition then guarantees partial exchangeability with respect to these types, and \cref{superlumpingmixture} follows by lumping from $K_{kn}$ down to $K_n$ as in the paragraph above.
\end{remark}

Below is a quick corollary which describes some of the simplest cases for the mixture $\nu$:

\begin{corollary}\label{mixturecorollary}
With the notation in \cref{superlumpingmixture}, in particular letting $\nu$ be the mixture distribution on the (row-stochastic) matrices $M$:
\begin{enumerate}
    \item[(a)] Suppose for all $n$, we have $K_n(x, y) = \pi_n(y)$ for some probability measure $\pi_n$. This occurs if and only if $\nu$ is supported only on matrices $M$ with rows all equal. (That is, the Markov chain mixes in just one step.)
    \item[(b)] Suppose that $\mf{X}$ has a group structure, and each $K_n$ is a random walk on the group $\mf{X}^n$ in the sense that
    \[
        K_n((x_1, \cdots, x_n), (y_1, \cdots, y_n)) = \pi_n((y_1 x_1^{-1}, \cdots, y_n x_n^{-1}))
    \]
    for some probability measure $\pi_n$. This occurs if and only if $\nu$ is supported on \textbf{$\mf{X}$-circulant matrices}, that is, matrices where $M_{ij} = m(x_j x_i^{-1})$ for some probability measure $m$ on $\mf{X}$. (That is, the Markov chain is a mixture of iid convolutions of the group.)
\end{enumerate}
\end{corollary}

To make this more concrete, consider again the case $|\mf{X}| = 2$. Then this corollary says that if $K_n(x, y) = \pi_n(y)$, then the chain is a mixture of $\begin{bmatrix} 1 - p & p \\ 1 - p & p \end{bmatrix}^{\otimes n}$ tensors (so the mixture distribution is supported only on the diagonal of $[0, 1]^2$), and if $K_n(x, y)$ is a function only of $yx^{-1}$, then it is a mixture of $\begin{bmatrix} 1 - p & p \\ p & 1 - p \end{bmatrix}^{\otimes n}$ tensors (so the mixture distribution is supported only on the antidiagonal of $[0, 1]^2$). 

\begin{proof}
The reverse directions are clear in both cases (indeed, tensors of matrices with all rows equal also have all rows equal for part (a), and tensors of $\mf{X}$-circulant matrices indeed evolve as stated in part (b)). For the forward directions, recall from the proof of \cref{superlumpingmixture} that $Q$ is almost surely the asymptotic empirical distribution of the $(X_i, Y_i)$s. For part (a), the distribution of $(Y_1, \cdots, Y_n)$ is independent of that of $(X_1, \cdots, X_n)$ by assumption, and the $X_i$s are iid from $\pi$. Thus the asymptotic empirical distribution is a product measure and we must have $Q(x, y) = \pi(x) m(y)$ for some probability measure $m$ on $\mf{X}$, and then $M(x, y) = m(y)$ will have all rows equal almost surely. Similarly for part (b), the random-walk structure implies that $Q(x, y) = \pi(x) m(yx^{-1})$ for some probability measure $m$, so that $M(x, y) = m(yx^{-1})$ as desired.
\end{proof}

Thinking about the various coordinates of $y$ in $K(x, y)$ as ``types'' of variables as in \cref{partialexchangeabilityremark} can also make this corollary more clear. In the case where $K(x, y)$ does not depend on $x$, the various coordinates of $y$ are in fact fully exchangeable rather than partially exchangeable, since $K_n(x, \cdot)$ does not depend on $x$ and thus
\[
    K_n(x, \sigma(y)) = K_n(\sigma(x), \sigma(y)) = K_n(x, y)
\]
for all permutations $\sigma \in S_n$. Thus only a single type of random variable is required, and the resulting mixture distribution from de Finetti / Ryll-Nardzewski specifies all rows of $M$ simultaneously. And when $K(x, y)$ depends only on $yx^{-1}$, we apply de Finetti / Ryll-Nardzewski to the coordinate-wise increments and again have just a single type of random variable for all coordinates.

\subsection{Some examples}\label{superlumpedexamples}

This section begins with some degenerate constructions to familiarize the reader with the setting and notation, and then it describes more substantial examples in which the different coordinates are naturally coupled. 

\begin{example}\label{trivialexamples}
Super-lumping Markov chains can be thought of as coordinate-by-coordinate evolution with some dependence between the coordinates. The following constructions correspond to the two extremes of ``completely independent'' and ``completely coupled:''
\begin{itemize}
    \item[(a)] Let $K_1$ be any Markov chain on $\mf{X}$. Then the tensor product $K_n = K_1^{\otimes n}$ evolves each coordinate independently via $K_1$ at each step, which indeed satisfies the super-lumping property. This corresponds to $\nu = \delta_{K_1}$ being a single point mass at a particular matrix.
    \item[(b)] Let $\pi$ be any probability distribution on $\mf{X}$. Then if $K_n$ samples a single element from $\pi$ and copies that to all coordinates, independently of the current state $x$, then this again satisfies the super-lumping property. In this case, $\nu$ is a mixture of the form
    \[
        \nu = \sum_{x \in \mf{X}} \pi(x) \delta_{M_x}, \quad \text{where }M_x(i, j) = 1\{j = x\},
    \]
    where each $M_x$ is the deterministic ``move to $x$'' Markov chain on $\mf{X}$.
    \item[(b')] Suppose $\mf{X}$ has a group structure. An alternative way to ``fully couple'' all coordinates of the chain is to sample $x'$ from $\pi$ and then evolve via $(x_1, \cdots, x_n) \mapsto (x'x_1, x'x_2, \cdots, x'x_n)$. This corresponds to case (b) of \cref{mixturecorollary} and instead yields $\nu = \sum_{x \in \mf{X}} \pi(x) \delta_{N_x}$, where $N_x(i, j) = 1\{ji^{-1} = x\}$.
\end{itemize}
\end{example}

Of course, these examples are simply meant to give simple illustrations of what the mixture distribution $\nu(dM)$ may look like, and the underlying chains are not very interesting. But cases (a) and (b') actually connect to a richer construction in \cref{dirichletprocessexample} below.

\medskip

We now construct two classes of more substantial examples, both motivated by the binary Burnside process and its combinatorial description. The first one is a deformation of the Burnside process on $C_k^n = \{0, 1, \cdots, k-1\}^n$: 

\begin{example}\label{weightedburnsidedefn}
Fix positive real numbers $c_{ij}$ for $0 \le i, j \le k-1$, and define $d_i = \sum_j c_{ij}$. Define the \textbf{weighted Burnside process} on $C_k^n = \{0, 1, \cdots, k-1\}^n$ as follows. Started at $x$, the following performs one step of the Markov chain:
\begin{itemize}
    \item Split the $n$ coordinates of $x$ into disjoint subsets $S_i = \{j: x_j = i\}$. For each $0 \le i \le k-1$, independently pick a permutation $\sigma_i$ of the indices $S_i$ according to the \textbf{Ewens distribution} with parameter $d_i$ (that is, sampling $\sigma_i$ with probability proportional to $(d_i)^{\# \text{cycles}(\sigma_i)}$). Together, this yields a permutation $\sigma \in S_n$.
    \item Split each $\sigma_i$ into disjoint cycles. Independently for each cycle of $\sigma_i$, assign $j$ to all coordinates in the cycle with probability $\frac{c_{ij}}{d_i}$. The resulting string in $C_k^n$ is the final state $y$.
\end{itemize}
\end{example}

The usual Burnside process on $C_k^n$ (pick a uniform permutation fixing the string, then a uniform string fixed by that permutation) corresponds to the case where $c_{ij} = \frac{1}{k}$ for all $i, j$. (Indeed, a Ewens($1$) permutation is exactly uniform.)

We claim that the weighted Burnside process always satisfies the super-lumping property, as long as we use constant weights $c_{ij}$ for all $n$. One way to see this is to repeat the combinatorial argument in \cite[Proposition 3.3]{diaconislinram1}: by the Feller coupling, if we sample a Ewens($\theta$)-permutation on $S_n$, write it in cycle notation, and erase all but $m$ of the values, the result is exactly a Ewens($\theta$)-permutation on $S_m$. (This relates to Pitman's Chinese restaurant process; see \cite[Chapter 3]{pitman}.) Thus, restricting to any subset of coordinates exactly gives the same weighted Burnside description on that subset of coordinates, and super-lumping is verified. But another strategy is to write out the transition kernel in closed-form, which we will do now (following the same strategy as in  \cite[Proposition 6.3]{diaconislinram2}).

\begin{proposition}\label{closedformweighted}
Let $K_n$ denote the transition matrix for the weighted Burnside process on $C_k^n$ with weights $c_{ij}$. Letting $(a)_m = a(a+1)\cdots(a+m-1)$ denote the rising factorial, we have
\[
    K_n(x, y) = \frac{\prod_{i,j=0}^{k-1} (c_{ij})_{n_{ij}}}{\prod_{i=0}^{k-1} (d_i)_{m_i}},
\]
where $n_{ij}$ denotes the number of coordinates with $x$-value $i$ and $y$-value $j$, and $m_i = \sum_j n_{ij}$. Furthermore, we also have
\[
    K_n = \int M^{\otimes n} d\nu(M),
\]
where the mixing distribution $\nu$ has all rows of $M$ independent, with the (zero-indexed) $i$th row distributed as Dirichlet($c_{i0}, \cdots, c_{i(k-1)}$).
\end{proposition}

\begin{proof}
As in the proposition statement, fix $x, y \in C_k^n$, let $n_{ij}$ denote the number of coordinates with $x$-value $i$ and $y$-value $j$, and take $m_i = \sum_j n_{ij}$. To calculate $K_n(x, y)$, we sum over all intermediate permutations that could have been achieved in $x \mapsto \{\sigma_i\} \mapsto y$. The cycle generating function tells us the normalizing constant for the Ewens distribution is $\sum_{\sigma \in S_n} \theta^{\#\text{cycles}(\sigma)} = (\theta)_n$. Thus letting $\sigma_{ij}$ denote the permutation on only the $n_{ij}$ coordinates, we have
\begin{align*}
K_n(x, y) &= \sum_{\substack{\{\sigma_{ij}\} \text{ for} \\ 0 \le i, j \le k-1}} \prod_{i=0}^{k-1} \frac{(d_i)^{\#\text{cycles}(\sigma_i)}}{(d_i)_{m_i}} \times  \prod_{i,j=0}^{k-1} \left(\frac{c_{ij}}{d_i}\right)^{\#\text{cycles}(\sigma_{ij})} \\
&= \prod_{i=0}^{k-1} \frac{1}{(d_i)_{m_i}}  \times\sum_{\substack{\{\sigma_{ij}\} \text{ for} \\ 0 \le i, j \le k-1}} \prod_{i,j=0}^{k-1} (c_{ij})^{\#\text{cycles}(\sigma_{ij})} \\
&= \prod_{i=0}^{k-1} \frac{1}{(d_i)_{m_i}}  \times\prod_{i,j=0}^{k-1} \sum_{\sigma_{ij}} (c_{ij})^{\#\text{cycles}(\sigma_{ij})} \\
&= \prod_{i=0}^{k-1} \frac{1}{(d_i)_{m_i}} \times \prod_{i,j=0}^{k-1} (c_{ij})_{n_{ij}},
\end{align*}
proving the first identity. Now writing out the rising factorials in terms of gamma and then multivariate beta functions, using that $(x)_n = \frac{\Gamma(x+n)}{\Gamma(x)}$ and $B(a_1, \cdots, a_k) = \frac{\Gamma(a_1) \cdots \Gamma(a_k)}{\Gamma(a_1 + \cdots + a_k)}$, yields the alternative representation 
\begin{align*}
    K_n(x, y) &= \frac{\prod_{i,j=0}^{k-1} \Gamma(c_{ij} + n_{ij}) \prod_{i=0}^{k-1} \Gamma(d_i)}{\prod_{i,j=0}^{k-1} \Gamma(c_{ij}) \prod_{i=0}^{k-1} \Gamma(d_i + m_i)} \\
    &= \prod_{i=0}^{k-1} \frac{B(c_{i0} + n_{i0}, \cdots, c_{i(k-1)} + n_{i(k-1)})}{B(c_{i0}, \cdots, c_{i(k-1)})}.
\end{align*}
Finally, plugging in the integral representation for the multivariate beta function 
\[
    B(a_1, \cdots, a_k) = \int_{\Delta_k} t_1^{a_1 - 1} \cdots t_k^{a_k - 1} d\vec{t}
\]
(where $\Delta_k$ is the $(k-1)$-dimensional simplex) in the numerator yields
\[
    K_n(x, y) = \int \prod_{i,j=0}^{k-1} M_{ij}^{n_{ij}} d\nu(M) \implies K_n = \int M^{\otimes n} d\nu(M),
\]
with $\nu$ exactly as specified in the proposition. 
\end{proof}

For example, ordinary binary Burnside has $k = 2$ and $c_{00} = c_{01} = c_{10} = c_{11} = \frac{1}{2}$. Thus the Dirichlet($\frac{1}{2}, \frac{1}{2}$) distribution takes the form $(1-p, p)$ for $p$ sampled from the arcsine distribution, which is exactly the observation from the introduction. More generally, the ``twisted Burnside process'' studied in \cite{diaconiszhong, fengpaguyo} corresponds to setting $c_{ij} = \frac{\theta}{k}$ for all $0 \le i, j \le k-1$.

\begin{corollary}\label{weightedreversible}
Suppose the weighted Burnside process satisfies $c_{ij} = c_{ji}$ for all $i, j$. Then the Markov chain is reversible with stationary distribution $\pi(x) \propto \prod_{i=0}^{k-1} (d_i)_{m_i}$, where $m_i$ is the number of coordinates of $x$ of value $i$ (since $\pi(x) K(x, y) = \pi(y) K(y, x) \propto \prod_{i,j} (c_{ij})_{n_{ij}}$). (In fact, $\pi(x) = \frac{1}{(d_0 + \cdots + d_{k-1})_n} \prod_{i=0}^{k-1} (d_i)_{m_i}$.)
\end{corollary}

This stationary distribution is exactly such that projecting onto the ``orbit space'' (that is, the state space of counts of each value in $\{0, 1, \cdots, k-1\}$) yields the \textbf{Dirichlet-multinomial distribution} with parameters $d_i$. In the binary case, this is exactly the \textbf{beta-binomial distribution} which appears in the analysis of the binary Burnside process \cite{diaconiszhong, diaconislinram2}; much more will be discussed soon in \cref{spectralsection}.

\medskip

For our last example, we construct a parametrized family of couplings of random walk on $\mf{X}$:

\begin{example}\label{dirichletprocessexample}
Let $\mf{X}$ be equipped with a group structure, $\mu$ be a probability measure on $\mf{X}$, and $\theta > 0$ be a parameter. Define the \textbf{coupled random walk} $K_n$ on $\mf{X}^n$ by the following dynamics:
\begin{itemize}
\item Sample a permutation $\sigma \in S_n$ from the Ewens distribution with parameter $\theta$.
\item Break $\sigma$ into cycles. Independently for each cycle, sample an element $x \in \mf{X}$ from $\mu$, and (left-)multiply by $x$ in all coordinates specified by the cycle.
\end{itemize}
Notice that as $\theta \to 0$, the permutation $\sigma$ will concentrate on the $n$-cycles, meaning that all $n$ coordinates will be incremented simultaneously by the same group element. (In fact, the limit is exactly the chain described in \cref{trivialexamples}, case (b').) And as $\theta \to \infty$, the permutation is concentrated on the identity, so all $n$ coordinates evolve independently according to random walk on the group with increment distribution $\mu$. (So this limit falls under \cref{trivialexamples}, case (a).)
\end{example}

We claim that the mixture distribution in this case is given by the \textbf{Dirichlet process} $\text{DP}(\mu, \theta)$ (defined in \cite{ferguson}), which is a distribution on probability distributions on $\mf{X}$ defined (and characterized) by
\[
    G \sim \text{DP}(\mu, \theta) \implies (G(S_1), \cdots, G(S_m)) \sim \text{Dirichlet}(\theta \mu(S_1), \cdots, \theta \mu(S_m)).
\]
for any finite partition $\mf{X} = \bigsqcup_{i=1}^m S_i$ of the state space. Specifically, we will show the following:

\begin{proposition}
With the notation in the definition of the coupled random walk and $G \sim \text{DP}(\mu, \theta)$ the Dirichlet process, let $M$ be the random $\mf{X}$-circulant matrix given by $M(x, y) = G(\{yx^{-1}\})$ (and $\nu$ be its law). Then $K_n = \int M^{\otimes n} d\nu(M)$.
\end{proposition}
\begin{proof}
Fix $a, b \in \mf{X}^n$. In order to go from $a$ to $b$ in one step, $\sigma$ must have cycles only within coordinates which share the same increment $b_j a_j^{-1}$. Only finitely many $x$s appear among these increments (since $n$ is fixed); write them as $x_1, \cdots, x_k$.

Letting $\sigma_i$ denote the permutation among the $n_i$ coordinates where $b_j a_j^{-1} = x_i$, we thus have
\begin{align*}
K(a, b) &= \sum_{\{\sigma_i\}} \frac{1}{(\theta)_n} \prod_{i} \theta^{\#\text{cycles}(\sigma_i)} \mu(x_i)^{\#\text{cycles}(\sigma_i)} \\
&= \frac{1}{(\theta)_n} \prod_{i} \sum_{\sigma_i \in S_{n_i}} (\theta \mu(x_i))^{\#\text{cycles}(\sigma_i)} \\
&= \frac{\prod_{i} (\theta \mu(x_i))_{n_i}}{(\theta)_n}.
\end{align*}
And this last expression exactly yields the mixture representation, since (by conditioning on $G$) we have $K(a, b) = \EE_G\left[\prod_i G(\{x_i\})^{n_i}\right]$ by the moments of the Dirichlet distribution (by forming the partition containing the $\{x_i\}$s and the complement).
\end{proof}

\section{Spectral analysis in the binary case and \cref{spectralbinarythm}}\label{spectralsection}
    
We now specialize to the binary case. This section builds on various techniques used in the works \cite{diaconislinram1, diaconislinram2}, and so quite a few definitions and constructions are required to state many of the results. Thus, instead of proving \cref{spectralbinarythm} all at once, we will state various parts of it more precisely and prove them one by one. It may be helpful to skip the proofs in this section on a first read.

\subsection{Eigenvalues and orthogonal polynomials}

This subsection uses ideas from \cite[Section 4]{diaconislinram1} to construct an explicit basis of eigenvectors for any reversible super-lumping chain on $C_2^n$.  One useful observation is that every two-state Markov chain has the same nontrivial left eigenvector $(1, -1)$, and so each tensor $\begin{bmatrix} 1 - p & p \\ 1 - q & q \end{bmatrix}^{\otimes n}$ has left eigenvector $(1, -1)^{\otimes n}$ of eigenvalue $(q-p)^n$. It turns out that this is essentially what leads to the eigenvalue structure:

\begin{proposition}\label{cannings1}
Let $\{K_n\}$ be any sequence of super-lumping Markov chains on $C_2^n$ with corresponding mixture distribution $\nu$. Then for each $n$, the eigenvalues of $K_n$ are given by 
\[
    \lambda_m = \EE_{\nu}[(q-p)^m] \quad \text{with algebraic multiplicity } \binom{n}{m}
\]
(if different $\lambda_m$s are equal, the multiplicities add). In particular, the spectral (resp. absolute spectral) gap of $K_n$ is $1 - \max(\lambda_1, \lambda_2)$ (resp. $1 - \max(|\lambda_1|, \lambda_2)$) for any $n \ge 2$. 
\end{proposition}
\begin{proof}
This argument takes inspiration from the ``multivariate Cannings argument'' of \cite[Lemma 3.2]{kharezhou}, though we are not directly using the result here since $K_n$ may not be reversible. The vector space of functions on $C_2^n$ is spanned by the monomials $\prod_{i \in S} x_i$, over all subsets $S \subseteq \{1, 2, \cdots, n\}$. The mixture representation says that if we start from a state $x \in C_2^n$, condition on the value of $(p, q)$, and let $X \in C_2^n$ be the state after one step of the Markov chain, we have
\[
    \EE_{x_i}[X_i | p, q] = \begin{cases} p, & \text{if }x_i = 0 \\ q, & \text{if }x_i = 1 \end{cases} \implies \EE_{x_i}[X_i | p, q] = p + (q-p) x_i,
\]
and that the $X_i$s are conditionally independent given $x, p, q$. Therefore for any monomial, we have
\[
    \EE_x\left[\prod_{i \in S} X_i \middle| p, q\right] = (q-p)^{|S|} \prod_{i \in S} x_i + (\text{lower-order polynomial in the }x_is),
\]
and so averaging over $(p, q) \sim \nu$ yields
\[
    K_n\left(\prod_{i \in S} x_i\right) = \EE_{\nu}\left[(q-p)^{|S|}\right] \prod_{i \in S} x_i + (\text{lower-order polynomial in the }x_is).
\]
Therefore in the monomial basis, with lower-order terms appearing before higher-order terms, the matrix $K_n$ is triangular with blocks of $\binom{n}{m}$ diagonal entries equal to $\EE_{\nu}[(q-p)^m]$, proving the claim. And for any $m \ge 2$, we have 
\[
    |\lambda_m| \le \EE_{\nu}[|q-p|^m] \le \EE_{\nu}[|q-p|^2] = \lambda_2,
\]
so that the spectral and absolute spectral gap indeed only depend on $\lambda_1, \lambda_2$.
\end{proof}

In the reversible case, we know that there will in fact be a basis of eigenvectors corresponding to the eigenvalue multiplicities above, which we can write out explicitly. To do so, recall that (by \cref{superlumpingmixture}) if $K_n$ satisfies the super-lumping property, then we automatically have $K_n(\sigma(x), \sigma(y)) = K_n(x, y)$ for any permutation $\sigma \in S_n$. This automatically implies, by Dynkin's criterion, that $K_n$ lumps to the ``levels'' $\{x \in C_2^n: |x| = i\}$, where $|x|$ denotes the number of ones in $x$. Write $K_n^{\text{lumped}}$ for the resulting Markov chain on $\{0, 1, \cdots, n\}$, and observe that this simply keeps track of the total count of ones as $K_n$ evolves.

Let $\pi_n$ denote the stationary distribution for the chain $K_n$ on $C_2^n$ -- if this is not unique, average over permutations so that it is invariant under $S_n$ -- and let $\mu_n$ be the corresponding lumped stationary distribution for $K_n^{\text{lumped}}$ on $\{0, 1, \cdots, n\}$, so that we have the relation
\[
    \pi_n(x) = \frac{\mu_n(|x|)}{\binom{n}{|x|}} \quad \text{for all }x \in C_2^n.
\]  

\begin{proposition}\label{cannings2}
With the notation in the discussion above and in \cref{cannings1}, now further assume that each $K_n$ is reversible with $\pi_n(x) > 0$ everywhere. For each subset $S$ of $[n]$, let $|x_S|$ denote the number of ones in $x$ among the coordinate set $S$. Then the functions
\[
    \left\{f_S(x) = (-1)^{|x_S|} \binom{|S|}{|x_S|} \frac{1}{\mu_{|S|}(|x_S|)}: S \subseteq [n]\right\}
\]
form a basis for the function space $L^2(C_2^n, \pi_n)$, and each $f_S$ is a right eigenvector of $K_n$ with eigenvalue $\lambda_{|S|}$.
\end{proposition}

The immediate takeaway here is that once we know the stationary distribution of a reversible super-lumping Markov chain, we get explicit formulas for a full basis of eigenvectors. In fact, these function values come from the orthogonal polynomials for the lumped stationary distributions $\mu_n$, and this will become clear in the proof. We first establish a useful general lemma:

\begin{lemma}\label{highestorthogonal}
For any positive measure $\mu_n$ on $\{0, 1, \cdots, n\}$, the degree-$n$ orthogonal polynomial $g_n$ on $\{0, 1, \cdots, n\}$ associated to $\mu_n$ is a multiple of
\[
    g_n(i) = (-1)^i \binom{n}{i} \frac{1}{\mu_n(i)}.
\]
\end{lemma}
\begin{proof}
By the definition of orthogonal polynomials, we must have
\[
    \sum_{i=0}^n f(i) g_n(i) \mu_n(i) = 0 \quad \text{for all polynomials }f \text{ of degree at most }(n-1).
\]
But we know that this holds if and only if $g_n(i) \mu_n(i)$ is a multiple of $(-1)^i \binom{n}{i}$, because up to a sign, $\sum_{i=0}^n f(i) (-1)^i \binom{n}{i}$ is the $n$th finite difference of $f$ started at $i = 0$, and the orthogonal polynomial must be unique up to a constant factor. Rearranging yields the result.
\end{proof}

\begin{proof}[Proof of \cref{cannings2}]
We begin by finding an eigenvector basis for $K_n^{\text{lumped}}$, now using the ``ordinary'' Cannings argument from \cite[Lemma 1]{diaconiszhong} because we are only tracking the number of ones. (Since $K_n$ is reversible, so is $K_n^{\text{lumped}}$.) Observe that when started from $x$, taking one step from $K_n^{\text{lumped}}$, and conditional on $(p, q)$, the result is distributed as the sum of independent binomials $\text{Bin}(x, q) + \text{Bin}(n-x, p)$. For any fixed $(p, q)$, if $X$ is the number of ones after one step of the lumped chain,
\[
    \EE_x\left[X^d \middle| p, q\right] = \sum_{i=0}^d \binom{d}{i} \EE\left[\text{Bin}(x, q)^i\right] \EE\left[\text{Bin}(n-x, p)^{d-i}\right].
\]
The $i$th moment of a Bin($x, q$) random variable is a polynomial in $x$ of degree at most $i$, so this entire expression is a polynomial in $x$ of degree at most $i + (d-i) = d$, with $x^d$ coefficient $\sum \binom{d}{i} q^i(-p)^{d-i} = (q-p)^d$. Averaging over $(p, q) \sim \nu$ shows that the same is true for $\EE_x[X^d]$ but with coefficient $\lambda_d$. Thus the orthogonal polynomials associated with $\mu_n$ form an eigenbasis; in particular, the degree-$n$ polynomial from \cref{highestorthogonal} is a right eigenvector for $K_n^{\text{lumped}}$ of eigenvalue $\lambda_n$.

\medskip

We can now use these polynomials to obtain (right) eigenvectors for the unlumped chain $K_n$, by making the following two observations:
\begin{enumerate}
    \item[(a)] If $g$ is an eigenvector of $K_m^{\text{lumped}}$, then $f(x) = g(|x|)$ is an eigenvector of $K_m$. (This comes from the symmetry $K_m(\sigma(x), \sigma(y)) = K_m(x, y)$.)
    \item[(b)] If $S$ is any subset of $[n]$ of size $m \le n$ and $f_m$ is an eigenvector of $K_m$, then $f(x) = f_m(x_S)$ is a right eigenvector of $K_n$. (This comes from the super-lumping property.)
\end{enumerate}

Thus for any subset $S$, we start with the degree-$m$ orthogonal polynomial for $\mu_m$ on $\{0, 1, \cdots, m\}$, then apply (a) to get an eigenvector for $K_m$ on the hypercube indexed by $S$. From there, applying (b) to lift that eigenvector to $C_2^n$ yields exactly the function $f_S$ in the proposition statement. 

Now it just remains to show that the $f_S$s indeed form a basis. For this, observe that the functions 
\[
    \left\{e_S(x) = (-1)^{|x_S|}: S \subseteq [n]\right\}
\]
form the Fourier basis for functions on $C_2^n$ (but now under the uniform distribution rather than $\pi_n$), and the change-of-basis coefficients in $f_S = \sum_T c_{S,T} e_T$ are given by 
\begin{align*}
    c_{S,T} &= \frac{1}{2^n} \sum_{x \in C_2^n} f_S(x) e_T(x) \\
    &= \frac{1}{2^n} \sum_{x \in C_2^n} (-1)^{|x_S|} (-1)^{|x_T|} \binom{|S|}{|x_S|} \frac{1}{\mu_{|S|}(|x_S|)}.
\end{align*}
If $T \not\subseteq S$, this coefficient is zero (for any $i \in T \setminus S$, flipping the $i$th coordinate of $x$ negates the summand so everything cancels out), and if $T = S$, we have
\[
    c_{S, S} = \frac{1}{2^n} \sum_{x \in C_2^n}\binom{|S|}{|x_S|} \frac{1}{\mu_{|S|}(|x_S|)} > 0.
\]
So the $c_{S,T}$ form a triangular matrix with nonzero diagonal entries if we order the subsets by increasing size, meaning the $\{f_S\}$ form a basis as desired.
\end{proof}

\begin{remark}
When these eigenvectors $\{f_S\}$ were constructed for the binary Burnside process in \cite{diaconislinram1, diaconislinram2}, part of the argument was that $f_{S_1}$ and $f_{S_2}$ were orthogonal if $|S_1| \ne |S_2|$, and therefore we only needed to prove linear independence among $f_S$ for a fixed subset size $S$. In general, this is true whenever the eigenvalues $\lambda_k$ are distinct, and in the binary Burnside case it was still true even though $\lambda_1 = \lambda_3 = \cdots = 0$.

Unfortunately, for some super-lumping chains, it is actually possible to have $\langle f_{S_1}, f_{S_2} \rangle_{\pi_n} \ne 0$ even if $|S_1| \ne |S_2|$. The implications of this are discussed when we construct an orthogonal basis of eigenvectors in \cref{schurweylsubsection}, and a concrete example, along with the reason this does not occur for binary Burnside, are discussed in \cref{nonorthogonality} and \cref{nonorthogonality2}.
\end{remark}

We now apply this to the weighted Burnside process from \cref{weightedburnsidedefn} above, which in particular answers a question of \cite{diaconiszhong} about an appropriate deformation of the binary Burnside process yielding Hahn polynomial eigenvectors:

\begin{example}\label{weightedburnsideeigenvectors}
Recall the results \cref{closedformweighted} and \cref{weightedreversible} for the weighted Burnside process. Translating to the notation of this section, if we choose weights so that $c_{01} = c_{10}$, then we get a reversible Markov chain on $C_2^n$ with stationary distribution
\[
    \pi_n(x) \propto (c_{00} + c_{01})_{n - |x|} (c_{10} + c_{11})_{|x|}.
\]
Therefore, the corresponding lumped chain on $\{0, 1, \cdots, n\}$ has stationary distribution $\mu_n$ which is beta-binomial with parameters $\alpha = c_{10} + c_{11}$ and $\beta = c_{00} + c_{01}$; in particular, for any $\alpha, \beta > 0$, there is always some choice of weights to make the stationary distribution beta-binomial with those parameters.

Unpacking the notation and proof of \cref{cannings2}, we thus see that the weighted Burnside process has the following basis of eigenvectors: for any subset $S \subseteq [n]$, the function
\[
    f_S(x) = (-1)^{|x_S|} \frac{(\alpha + \beta)_{|S|}}{(\alpha)_{|x_S|} (\beta)_{|S| - |x_S|}}
\]
is an eigenvector for the Markov chain $K_n$ with eigenvalue 
\[
    \lambda_{|S|} = \EE\left[(q-p)^{|S|}\right], \quad p \sim \text{Beta}(c_{01}, c_{00}), \,\, q \sim \text{Beta}(c_{11}, c_{10}) \text{ independent}.
\]
Furthermore, if we run the weighted Burnside process and only keep track of the number of ones in the binary string, the result is a Markov chain on $\{0, 1, \cdots, n\}$ where the degree-$m$ Hahn$(\alpha, \beta$) polynomial is an eigenvector of eigenvalue $\lambda_m$ for all $0 \le m \le n$.
\end{example}

We will see that because the eigenvalues for these chains are just moments of explicit random variables (differences of independent Betas), the mixing time analysis in \cref{weightedsubsection} will actually be relatively tractable even as the parameters vary. 

\subsection{Schur--Weyl duality and an explicit orthonormal basis}\label{schurweylsubsection}

In the previous subsection, we constructed an eigenvector basis $\{f_S\}$ indexed by subsets of $[n]$. Eigenvectors of different eigenvalues are then orthogonal, and as discussed in the remark before \cref{weightedburnsideeigenvectors}, it actually turned out for binary Burnside that $\langle f_{S_1}, f_{S_2} \rangle_{\pi_n} = 0$ as long as $|S_1| \ne |S_2|$. However, the eigenvectors are typically not orthogonal if $|S_1| = |S_2|$, and in fact \textit{they can sometimes be non-orthogonal even when $|S_1| \ne |S_2|$} if the eigenvalues $\lambda_{|S_1|} = \lambda_{|S_2|}$ agree (see \cref{nonorthogonality}).

This section shows how we can obtain a full orthonormal basis of eigenvectors, which will be helpful in the next subsection for obtaining per-state $\ell^2$ mixing time bounds. It turns out that abstracting the construction in \cite{diaconislinram2}, \textit{plus adding an additional orthogonalization step}, allows us to write out a general recipe for \textit{any} reversible super-lumping Markov chain on $C_2^n$.

Many of the ideas here originate from \cite[Section 2]{diaconislinram2} but are adapted to a more general setting. Please note that \textit{this subsection uses different notation from the rest of the paper}, because it will be easier to notate some of the functions and read many of the computations. Specifically, we identify the function space $L^2(C_2^n, \pi_n)$ with the tensor space $\text{span}(\{v_0, v_1\})^{\otimes n}$ and write $v_S$ for the tensor product basis element which is $v_1$ in the coordinates of $S$ and $v_0$ in the others. Throughout this section, $n$ is fixed and $\pi$ refers to $\pi_n$.

Recall that for any fixed $m \in \{0, 1, \cdots, \lfloor n/2 \rfloor\}$, we can define the column reading tableau of shape $(n-m, m)$ to be the standard Young tableau
\[
    T = 
    \begin{array}{l}    \boxed{1}\boxed{3}\boxed{5}\boxed{\phantom{1}\cdots\phantom{1}}\boxed{2m-1}\boxed{2m+1}\boxed{2m+2}\boxed{\phantom{1}\cdots\phantom{1}}\boxed{n-1}\boxed{\phantom{1}n\phantom{1}} \\\boxed{2}\boxed{4}\boxed{6}\boxed{\phantom{1}\cdots\phantom{1}}\boxed{2m\phantom{22\,2}}
    \end{array},
\]
and then for each transposition $s_j = (j, j+1) \in S_n$ we have the associated element of the group algebra
\[
    \tau_j = s_j + \frac{1}{M_j - M_{j+1}} \in \CC[S_n],
\]
where $M_r = \sum_{i=1}^{r-1} s_{ir}$ are the Jucys-Murphy elements. The idea now is to define a set of vectors $\{g_Q^{m, i}\}$, irrespective of the $K_n$s or $\pi_n$s, which are mutually orthogonal, and then to use those to construct a set of eigenvectors $\{f_Q^{m, \ell}\}$ of $K_n$ which are also mutually orthogonal.

\medskip

For the $g$ vectors, we define, for any $m \in \{0, 1, \cdots, \lfloor n/2 \rfloor\}$ and any $\ell \in \{0, 1, \cdots, n - 2m\}$ (and letting $T$ be the column reading tableau of shape $(n-m, m)$),
\[
    g_T^{m, \ell} = (v_{01} - v_{10})^{\otimes m} \otimes \left(\sum_{S \in \binom{[n-2m]}{\ell}} v_S\right).
\]
Let $Q$ be a tableau of shape $(n-m, m)$. Then (see \cite[Equation 2.13]{diaconislinram2}) if $Q$ has second row $a_1, \cdots, a_m$ and is obtained from $T$ via a particular sequence of adjacent transpositions
\begin{equation}\label{cQdefn}
Q = c_Q^{(1)}\cdots c_Q^{(m)}T, \quad \text{where} \quad c_Q^{(r)} = \begin{cases}
    s_{a_r-1}\cdots s_{2r+1}s_{2r},&\hbox{if $a_r>2r$,} \\
    1, &\hbox{if $a_r=2r$,} \end{cases}
\end{equation}
we get a corresponding product $\tau_Q$ of the $\tau_j$s by replacing each $s_j$ with $\tau_j$, and we define
\[
    g_Q^{m, \ell} = \tau_Q g_T^{m, \ell} \quad \text{ for any tableau }Q \text{ of shape }(n-m, m).
\]
During the proof of \cite[Theorem 2.2]{diaconislinram2}, these vectors were shown to be orthogonal under the stationary distribution $\pi_n(x) = \frac{1}{\binom{n}{|x|}(n+1)}$, but in fact the same holds true for \textit{any} $S_n$-invariant measure. Indeed, here are the main steps of the proof, though we encourage the reader to read the original argument for more details. For a Young tableau $Q$, the \textbf{content} $\text{ct}(Q(r))$ is the column number minus the row number of the box containing $r$ in $Q$.
\begin{itemize}
    \item For each tableau $Q$ and integer $m \le i \le n-m$, a particular one-dimensional subspace $V_Q^{(i)}$ is defined before \cite[Equation 2.4]{diaconislinram2} to be the intersection of the ``level spaces'' $V^{(i)}$ (spanned by $v_S$ for $|S| = i$) and the ``tableau spaces'' $V_Q$ (certain simultaneous eigenvectors for the Jucys-Murphy elements; see the next point).
    \item By a direct computation, we have $M_r g_T^{m, \ell} = \text{ct}(T(r)) g_T^{m, \ell}$ for all $r$, so $g_T^{m, \ell} \in V_T^{(m+\ell)}$.
    \item Each $\tau_Q$ is a vector space isomorphism $V_T^{(i)} \to V_Q^{(i)}$ for all $i$, so $g_Q^{m, \ell} \in V_Q^{(m+\ell)}$ (and furthermore the vector is nonzero).
    \item The subspaces $V_Q^{(i)}$ are all mutually $\langle \cdot, \cdot\rangle_\pi$-orthogonal, since $V^{(i)} \perp V^{(j)}$ for $i \ne j$ and $V_P \perp V_Q$ if $P \ne Q$. Indeed, this step is the only one that references the stationary distribution, and it holds because $\langle w v_S, w v_T \rangle_{\pi} = \langle v_S, v_T \rangle_{\pi}$ for any transposition $w$ (because $\pi$ is invariant under $S_n$). Thus the $M_r$ are self-adjoint for any $\pi_n$ coming from a super-lumping chain.
\end{itemize}

In this notation, the eigenvectors from \cref{cannings2} can be written
\[
    f_S = \sum_{T \subseteq \{1, \cdots, n\}} (-1)^{|S \cap T|} \binom{|S|}{|S \cap T|} \frac{1}{\mu_{|S|}(|S \cap T|)} v_T,
\]
and we have already proved that the $f_S$ form a basis of the function space. In fact (from the proof), each $f_S$ is a multivariate polynomial on $C_2^n$ of degree exactly $|S|$, since each Fourier basis element $(-1)^{|x_S|} = \prod_{i \in S} (1- 2x_i)$ is also of that degree.

\begin{proposition}\label{schurweylconstruction}
Take the same assumptions and notation as \cref{cannings2} (reversible super-lumping chains with positive stationary distribution). Let $\Phi_1$ be the linear map sending $v_S$ to $f_S$ for each subset $S \subseteq [n]$. Also let $\Phi_2$ be the linear ``orthogonalization'' map which sends $f_S$ to $f_S - \mathrm{Proj}_{|S|-1} f_S$, where $\mathrm{Proj}_{d}$ is the projection onto the linear space of at-most-degree-$d$ polynomials. Finally, define $\Phi = \Phi_2 \circ \Phi_1$.

For each $m \in \{0, 1, \cdots, \lfloor n/2 \rfloor\}$, each $\ell \in \{0, 1, \cdots, n-2m\}$, and each tableau $Q$ of shape $(n-m, m)$, define 
\[
    f_Q^{m, \ell} = \Phi(g_Q^{m, \ell}).
\]
Then $\{f_Q^{m, \ell}\}$ form an orthogonal basis of (right) eigenvectors of $K_n$, where $f_Q^{m, \ell}$ has eigenvalue $\lambda_{m + \ell}$. (A more explicit expression also appears in \cref{schurweylconstruction2} below, and the normalizing factor appears in \cref{schurweylconstruction3}.)
\end{proposition}

In words, recall that each $g_Q^{m, \ell}$ is a linear combination of $v_T$s where $|T| = m + \ell$. The image of each of those $v_T$s is $\Phi_2(f_T)$; each $f_T$ is an eigenvector of eigenvalue $\lambda_{m + \ell}$, and it turns out the same is still true after applying $\Phi_2$. Thus, $f_Q^{m, \ell}$ is a particular linear combination of eigenvectors of the same eigenvalue, where the coefficients are given by the values of $g_Q^{m, \ell}$.

\begin{proof}
Since the $f_S$s are linearly independent, the map $\Phi_1$ is a vector space isomorphism. $\Phi_2$ is also a vector space isomorphism because it is triangular in a basis ordered by increasing degree, so $\Phi = \Phi_2 \circ \Phi_1$ is a vector space isomorphism. In fact, it is an $S_n$-module isomorphism because for any $w \in S_n$,
\[
    w \Phi_1(v_S) = wf_S = f_{wS} = \Phi_1(v_{wS}) = \Phi_1(wv_S),
\]
and the orthogonalization $\Phi_2$ also commutes with permuting the variables. So because $\{g_Q^{m, \ell}\}$ form a basis, $\{f_Q^{m, \ell}\}$ form a basis as well. 

Now for any subset $S$, recall from the proof of \cref{cannings1} that $K_n$ sends polynomials of degree at most $|S| - 1$ to that same space. Since $K_n$ is self-adjoint, this implies that it commutes with the projection and so
\begin{align*}
    K_n \Phi_2(f_S) &= K_n (f_S - \mathrm{Proj}_{|S|-1} f_S) \\
    &= \lambda_{|S|} f_S - \mathrm{Proj}_{|S|-1} K_n f_S \\
    &= \lambda_{|S|} (f_S - \mathrm{Proj}_{|S|-1} f_S) \\
    &= \lambda_{|S|} \Phi_2(f_S).
\end{align*}
So, as discussed before the proof, $f_Q^{m, \ell}$ will be a linear combination of eigenvectors all of eigenvalue $\lambda_{m + \ell}$ -- in particular, a polynomial of degree $(m + \ell)$ -- and it remains only to show orthogonality. We have $f_Q^{m, \ell} \in V_Q$ for all tableaux $Q$, since for any Jucys-Murphy element $M_r$ we have
\begin{equation}\label{contenteqn}
    M_r f_Q^{m, \ell} = M_r \Phi(g_Q^{m, \ell}) = \Phi(M_r g_Q^{m, \ell}) = \Phi(\text{ct}(Q(r)) g_Q^{m, \ell}) = \text{ct}(Q(r)) \Phi(g_Q^{m, \ell}) = \text{ct}(Q(r)) f_Q^{m, \ell},
\end{equation}
and the $V_Q$ are mutually orthogonal. So recalling that $m$ is determined by the shape of $Q$, it remains to show that $f_Q^{m, \ell_1}$ and $f_Q^{m, \ell_2}$ are orthogonal for $\ell_1 < \ell_2$. And this is true by construction, since $f_Q^{m, \ell_2}$ is orthogonal to polynomials of degree less than $(m + \ell_2)$, in particular $f_Q^{m, \ell_1}$.
\end{proof}

One reason why having an orthogonal basis of eigenvectors is useful is for computing chi-square distance to stationarity after $s$ steps of the Markov chain started from $x$,
\[
    \chi_x^2(s) = \sum_{i \ne 0} f_i^2(x) \beta_i^{2s}
\]
where we sum over an \textit{orthonormal} basis $\{f_i\}$ of right eigenvectors with eigenvalues $\{\beta_i\}$, excluding the trivial eigenvector $f_0 = 1$. Thus, it would be useful to be able to write $f_Q^{m, \ell}$ more explicitly so that its values can be used for computations. Observe that because $f_Q^{m, \ell} \in V_Q$, we must have
\begin{align}\label{fQintermsofgQ}
    f_Q^{m, \ell} = \sum_{i=0}^{n-2m} T_{n,m,\ell}(i) g_Q^{m, i}
\end{align}
for some scalars $T_{n,m,\ell}(i)$. (Indeed, because $\Phi$ commutes with the elements $\tau_j$ used to define $f_Q^{m, \ell}$ from $f_T^{m, \ell}$, the scalars do not depend on the tableau $Q$, only the shape.) This is a particularly convenient expression to work with, because each $g_Q^{m, i}$ is only nonzero in the entries at level $m+i$. Observe also that we can explicitly compute
\begin{align}\label{tiltingweight}
    \langle g_T^{m, i}, g_T^{m, i} \rangle_\pi &= \left\langle (v_{01} - v_{10})^{\otimes m} \otimes \left(\sum_{S \in \binom{[n-2m]}{i}} v_S\right), (v_{01} - v_{10})^{\otimes m} \otimes \left(\sum_{S \in \binom{[n-2m]}{i}} v_S\right) \right\rangle_\pi \nonumber \\
    &= 2^m \binom{n-2m}{i} \frac{\mu(m+i)}{\binom{n}{m+i}}.
\end{align}

\begin{proposition}\label{schurweylconstruction2}
Continue using the notation in \cref{schurweylconstruction}, and recall that $\mu$ is the stationary distribution on $\{0, 1, \cdots, n\}$ obtained by lumping $\pi$ to the number of ones. Define the tilted measure on $\{0, \cdots, n-2m\}$
\[
    \mu_{n,m}(i) = \mu(m+i)  \cdot \frac{\binom{n-2m}{i}}{\binom{n}{m+i}}.
\]
Then $f_Q^{m, \ell}$ is a scalar multiple of $\sum_{i=0}^{n-2m} T_{n,m,\ell}(i) g_Q^{m, i}$, where $T_{n, m, \ell}(i)$ are the values of the degree-$\ell$ orthogonal polynomial on $\{0, \cdots, n-2m\}$ with respect to $\mu_{n,m}(i)$. 
\end{proposition}

In the case where no additional orthogonalization is needed, for example in the binary Burnside process, our argument also gives a formula \cref{tnmliconstants} for the values of these orthogonal polynomials in terms of a binomial coefficient sum, including the correct scaling factor. Of course, if we are computing with a normalized orthonormal basis (for example in \cref{onestepresult} later in the paper), the scaling factor will cancel out anyway.

Before we prove this result, the following computations illustrate that these ``tilted orthogonal polynomials'' are usually quite manageable -- in fact, binomial stays binomial, and beta-binomial stays beta-binomial but with shifted parameters:

\begin{example}\label{krawtchoukandhahn}
Here are two families of stationary distributions which arise in super-lumping chains, corresponding to cases (2) and (3) of \cref{reversiblec2ncharacterization}.
\begin{itemize}
    \item Suppose $\mu(i) = \binom{n}{i} s^i (1-s)^{n-i}$ is binomial on $\{0, 1, \cdots, n\}$. Then 
    \[
        \mu_{n,m}(i) = s^m(1-s)^m \binom{n-2m}{i} s^i (1-s)^{n-2m-i}
    \]
    is a multiple of binomial on $\{0, 1, \cdots, n-2m\}$. Thus the scalars $T_{n,m,\ell}(i)$ are the values of Krawtchouk polynomials.
    \item Suppose $\mu(i) = \binom{n}{i} \frac{(\alpha)_i (\beta )_{n-i}}{(\alpha + \beta)_n}$ is beta-binomial on $\{0, 1, \cdots, n\}$ with parameters $(\alpha, \beta)$. Then 
    \[
        \mu_{n,m}(i) = \binom{n-2m}{i} \frac{(\alpha)_{i+m}(\beta)_{n-m-i}}{(\alpha + \beta)_n} = \frac{(\alpha)_m (\beta)_m}{(\alpha + \beta)_{2m}}\binom{n-2m}{i} \frac{(\alpha + m)_i (\beta + m)_{n - 2m -i}}{(\alpha + \beta + 2m)_{n - 2m}}
    \]
    is a multiple of beta-binomial on $\{0, 1, \cdots, n-2m\}$ but with parameters $(\alpha+m, \beta+m)$, so the scalars $T_{n,m,\ell}(i)$ are the values of Hahn polynomials.
\end{itemize}
In fact, in these examples (see \cref{nonorthogonality2}), no additional orthogonalization is required and so \cref{tnmliconstants} gives us formulas for the values of the orthogonal polynomials.
\end{example}

\begin{proof}[Proof of \cref{schurweylconstruction2}]
Fix $n, m, \ell$. As mentioned above, the scalars $T_{n,m,\ell}(i)$ are independent of the tableau $Q$, so we will take $Q = T$ the column reading tableau of shape $(n-m, m)$. We have
\[
    f_T^{m, \ell} = \Phi_2 \circ \Phi_1(g_T^{m, \ell}) =  \sum_{i=0}^{n-2m} T_{n,m,\ell}(i) g_T^{m, i},
\]
and if we define $h_T^{m, \ell} = \Phi_1(g_T^{m, \ell})$, then this vector also lies in $V_Q$ by replacing $\Phi$ by $\Phi_1$ in \cref{contenteqn}, so we also have
\begin{equation}\label{tnmliprimconstants}
    \Phi_1(g_T^{m, \ell}) = \sum_{i=0}^{n-2m} T'_{n,m,\ell}(i) g_T^{m, i}
\end{equation}
for some constants $T'_{n,m,\ell}$. 

\medskip

First, we calculate $T'_{n,m,\ell}(i)$ and show that they are the values of a degree-$\ell$ polynomial. Each $g_T^{m, i}$ is a sum of $v_S$s with $|S| = m+i$, and in particular this means no two $g_T^{m, i}$ terms contribute to the same $v_S$. Furthermore, $g_T^{m, i}$ has coefficient $1$ for the state $v_{S_i} = v_{01}^{\otimes m} \otimes \left(v_1^{\otimes i} \otimes v_0^{\otimes (n-2m-i)}\right)$. Thus, 
\[
    T'_{n,m,\ell}(i) = \text{coefficient of }v_{S_i} \text{ in }h_T^{m, \ell}.
\]
But that coefficient can be explicitly computed in terms of the eigenvectors $f_S$, since $h_T^{m, \ell} = \Phi_1(g_T^{m, \ell})$ is the linear combination of $f_S$s with coefficients given by the values of $g_T^{m, \ell}$. Therefore,
\begin{align*}
T'_{n,m,\ell}(i) &= \sum_{S \subseteq \{1, \cdots, n\}} g_T^{m, \ell}(v_S) f_S(v_{S_i}) \\
&= \sum_{\substack{S = \bigcup_{k=1}^{m} \{2k - i_k\} \cup U: \\ i_1, \cdots, i_m \in \{0, 1\}, \\ U \subseteq \{2m+1, \cdots, n\}, |U| = \ell \\ }} (-1)^{i_1 + \cdots + i_m} f_S(v_{S_i})
\end{align*}
since the value of $g_T^{m, \ell}(v_S)$ is nonzero if and only if $S$ contains one of $\{1, 2\}$, one of $\{3, 4\}$, and so on, up to one of $\{2m-1, 2m\}$, along with some $\ell$-subset of $\{2m+1, \cdots, n\}$, and among each pair, picking the first element picks up a negative sign (because of the $v_{01} - v_{10}$ term). For any such subset $S$, we have $|S| = m + \ell$ and we can compute 
\[
    |S \cap S_i| = m - (i_1 + \cdots + i_m) + |U \cap S_i|. 
\]  
Thus plugging in, we find that
\begin{align*}
T'_{n,m,\ell}(i) &= \sum_{\substack{S = \bigcup_{k=1}^{m} \{2k - i_k\} \cup U: \\ i_1, \cdots, i_m \in \{0, 1\}, \\ U \subseteq \{2m+1, \cdots, n\}, |U| = \ell \\ }} (-1)^{i_1 + \cdots + i_m} \left((-1)^{ m - (i_1 + \cdots + i_m) + |U \cap S_i|} \binom{m+\ell}{|S \cap S_i|} \frac{1}{\mu_{m+\ell}(|S \cap S_i|)}\right) \\
&= (-1)^m \sum_{\substack{S = \bigcup_{k=1}^{m} \{2k - i_k\} \cup U: \\ i_1, \cdots, i_m \in \{0, 1\}, \\ U \subseteq \{2m+1, \cdots, n\}, |U| = \ell \\ }}  (-1)^{|U \cap S_i|} \binom{m+\ell}{|S \cap S_i|} \frac{1}{\mu_{m+\ell}(|S \cap S_i|)}.
\end{align*}
Splitting this sum up over the value of $a = m - (i_1 + \cdots + i_m)$ and $b = |U \cap S_i|$ yields
\begin{equation}\label{tnmliconstants}
    T'_{n,m,\ell}(i) = (-1)^m \sum_{a=0}^m \sum_{b=0}^{\ell} \binom{m}{a} \binom{i}{b} \binom{n-2m-i}{\ell-b} (-1)^b \binom{m+\ell}{a+b} \frac{1}{\mu_{m+\ell}(a+b)}
\end{equation}
(the binomial coefficient factors are the total number of ways to get a given $a$ and $b$). In particular, for any fixed $a, b$, the summand is a polynomial in $i$ of degree $\ell$ with leading coefficient the same sign as $(-1)^{\ell-b}(-1)^b = (-1)^{\ell}$, which is constant. Thus the whole expression $T'_{n, m, \ell}(i)$ is a polynomial in $i$ of degree exactly $\ell$. 

Now applying $\Phi_2$ to $\Phi_1(g_T^{m, \ell})$ keeps it in the subspace $V_T = \text{span}\{g_T^{m, i}\}$ (again because the projection commutes with the action of $S_n$), and it subtracts off polynomials of degree at most $m + \ell - 1$. In other words, we can write 
\[
    f_T^{m, \ell} = \Phi_1(g_T^{m, \ell}) - \sum_{a=0}^{\ell - 1} c_a \Phi_1(g_T^{m, a})
\]
for some constants $c_a$. If we plug in \cref{tnmliprimconstants} into all terms on the right, we see that the resulting coefficient for $g_T^{m,i}$ is $T'_{n,m,\ell}(i)$ (a polynomial of degree $\ell$) minus a linear combination of $T'_{n,m,a}(i)$ (polynomials of lower degree). Thus $T_{n,m,\ell}(i)$ is also a polynomial in $i$ of degree exactly $\ell$.

But remembering now that $f_T^{m, \ell_1}$ and $f_T^{m, \ell_2}$ are $\pi$-orthogonal for $\ell_1 \ne \ell_2$, and that the $g_T^{m, \ell}$s are mutually orthogonal, we must have
\begin{align*}
0 &= \langle f_T^{m, \ell_1}, f_T^{m, \ell_2} \rangle_\pi \\
&= \left\langle \sum_{i=0}^{n-2m} T_{n,m,\ell_1}(i) g_T^{m, i}, \sum_{j=0}^{n-2m} T_{n,m,\ell_2}(j) g_T^{m, j} \right\rangle \\
&= \sum_{i=0}^{n-2m} T_{n,m,\ell_1}(i) T_{n,m,\ell_2}(i) \langle g_T^{m, i}, g_T^{m, i} \rangle,
\end{align*}
and plugging in \cref{tiltingweight} yields that
\[
    0 = \sum_{i=0}^{n-2m} T_{n,m,\ell_1}(i) T_{n,m,\ell_2}(i) \mu_{n,m}(i).
\]
In other words, because each $T_{n,m,\ell}$ is a polynomial of degree $\ell$, it must be the orthogonal polynomial with respect to $\mu_{n,m}$, completing the proof.
\end{proof}

Finally, we compute the normalizing constants that make $f_Q^{m, \ell}$ into an orthonormal (not just orthogonal) basis. We omit some details of the proof here, since it is essentially identical to that of the last part of \cite[Theorem 2.2]{diaconislinram2}:

\begin{proposition}\label{schurweylconstruction3}
Use the same notation as \cref{schurweylconstruction} and \cref{fQintermsofgQ}. For any tableau $Q$ defined by the particular series of adjacent transpositions in \cref{cQdefn}, define the constant
\[
    \gamma_Q = \gamma_Q^{(1)}\cdots \gamma_Q^{(m)}, \quad \text{where} \quad \gamma_Q^{(r)} =  \begin{cases} \frac{((a_r-2r+1)^2-1)}{(a_r-2r+1)^2}\cdots \frac{(3^2-1)}{3^2}\cdot \frac{(2^2-1)}{2^2}, &\text{if } a_r>2r, \\ 
    1, & \text{if }a_r = 2r.\end{cases}
\]
Then we have
\begin{align*}
    \langle f_Q^{m, \ell}, f_Q^{m, \ell} \rangle_\pi &= \gamma_Q \cdot 2^m \sum_{i=0}^{n-2m} T_{n,m,\ell}(i)^2 \mu_{n,m}(i).
\end{align*}
In other words, the normalizing constant for $f_Q^{m, \ell}$ is expressed exactly in terms of the normalizing constant for the orthogonal polynomials $T_{n,m,\ell}$ on $\{0, 1, \cdots, n-2m\}$.
\end{proposition}

In particular, in natural examples such as the weighted Burnside process in \cref{weightedburnsideeigenvectors}, the $L^2$-normalizing constants can be calculated from the well-known normalizing constants for certain families of orthogonal polynomials. This was exactly the strategy used in \cite[Corollary 4.2]{diaconislinram2}, though note that we use a different convention for the beta-binomial distribution here.

\begin{proof}[Proof sketch]
As in \cite[Theorem 2.2]{diaconislinram2}, we can first explicitly compute that
\[
    \langle g_T^{m, i}, g_T^{m, i} \rangle_\pi = 2^m \mu(m+i)\frac{\binom{n-2m}{i}}{\binom{n}{m+i}} = 2^m \mu_{n,m}(i),
\]
since $g_T^{m, i}$ is nonzero only on level $(m+i)$. So because $f_T^{m, \ell}$ is a linear combination of the $g_T^{m, i}$s, which are orthogonal, we have
\[
    \langle f_T^{m, \ell}, f_T^{m, \ell} \rangle_\pi = \sum_{i=0}^{n-2m} T_{n,m,\ell}(i)^2 \langle g_T^{m, i}, g_T^{m, i} \rangle_\pi,
\]
yielding the desired result for the column reading tableau $T$. Now we can transfer inner products from $T$ to $Q$ by observing that for any transposition $s_i$ used in \cref{cQdefn}, we have (by \cref{contenteqn} and \cite[Lemma 2.1]{diaconislinram2})
\begin{align*}
\langle f^{m, \ell}_{s_iQ}, f^{m, \ell}_{s_iQ}\rangle_\pi 
&= \langle \tau_i f^{m, \ell}_Q, \tau_i f^{m, \ell}_Q\rangle_\pi  \\
&= \langle f^{m, \ell}_Q, \tau_i^2 f^{m, \ell}_Q \rangle_\pi  \\
&= 
\frac{ (\mathrm{ct}(Q(i))-\mathrm{ct}(Q(i+1))+1)(\mathrm{ct}(Q(i))-\mathrm{ct}(Q(i+1))-1)}{(\mathrm{ct}(Q(i))-\mathrm{ct}(Q(i+1)))^2}
\langle f^{m, \ell}_Q, f^{m, \ell}_Q\rangle_\pi,
\end{align*}
and plugging in the values of the contents $\mathrm{ct}(Q(i))$ yields the successive terms appearing in $\gamma_Q^{(r)}$.
\end{proof}

\subsection{Mixing time analysis for weighted binary Burnside}\label{weightedsubsection}

We will now apply the results above to obtain mixing time bounds for the weighted (reversible, binary) Burnside process discussed in \cref{weightedburnsideeigenvectors}. The purpose of this subsection is to show that analogous results to those in \cite{diaconislinram1, diaconislinram2} \textit{can concisely be established} more generally without much work.

We will study convergence of the Markov chain to stationarity using the chi-square distance (see \cite[Section 2.1]{diaconislinram1} for more background), defined by
\[
    \chi_x^2(s) = \sum_{y \in C_2^n} \frac{(K^s(x, y) - \pi(y))^2}{\pi(y)}
\]
(here $x$ is the starting state, and $s$ is the number of steps of the Markov chain run). First of all, we can establish the same order $\frac{n}{\log n}$ mixing time for general reversible weights:

\begin{proposition}\label{curiouslyslowlyweighted}
Consider the reversible weighted Burnside process on $C_2^n$ from \cref{weightedburnsideeigenvectors} with $c_{01} = c_{10}$. Fix any $\varepsilon \in (0, 1)$ and define $D_1 = \min(c_{00} + c_{11}, c_{01} + c_{10})$. Then after $s = \lceil (1+\varepsilon)\frac{\log 2}{2D_1}\frac{n}{\log n} \rceil$ steps, the chi-square distance to stationarity satisfies $\chi_x^2(s) \to 0$ as $n \to \infty$ for any starting state $x$. 

Meanwhile, if $x^{(n)} \in C_2^n$ denote the states with $\lfloor n/2 \rfloor$ zeros followed by $\lceil n/2 \rceil$ ones, then after $s = \lfloor (1-\varepsilon)\frac{\log 2}{2D_1}\frac{n}{\log n} \rfloor$ steps, we have $\chi_{x^{(n)}}^2(s) \to \infty$ as $n \to \infty$.
\end{proposition}

For this, we first establish some concrete upper bounds on the eigenvalues:

\begin{lemma}\label{betamomentbound}
Define $X = X_1 - X_2$ for $X_1 = \text{Beta}(c_{11}, c_{10})$ and $X_2 = \text{Beta}(c_{01}, c_{00})$ independent random variables. Let $D_1 = \min(c_{00} + c_{11}, c_{01} + c_{10})$ as above. Then for any positive integer $k$, we have
\[
    \EE[|X|^k] \le \frac{D_2}{k^{D_1}}, \quad D_2 = 2\left(\frac{\Gamma(c_{10} + c_{11}) \Gamma(c_{00} + c_{01})}{\Gamma(c_{00}) \Gamma(c_{11})} + \frac{\Gamma(c_{10} + c_{11}) \Gamma(c_{00} + c_{01}) }{\Gamma(c_{01}) \Gamma(c_{10})}\right).
\]
\end{lemma}

\begin{proof}
Split up the expectation into the regions where $X_1 \ge X_2$ and $X_1 \le X_2$. In the former, we have (writing out the beta density)
\begin{align*}
    \EE[X^k; X_1 \ge X_2] &= \frac{\iint_{0 \le x_2 \le x_1 \le 1} \color{blue}x_1^{c_{11} - 1} (1 - x_2)^{c_{00} - 1} \color{black}(1 - x_1)^{c_{10} - 1} x_2^{c_{01} - 1}  (x_1 - x_2)^k dx_1 dx_2}{B(c_{10}, c_{11}) B(c_{01}, c_{00})} \\
     &\le \frac{\iint_{0 \le x_2 \le x_1 \le 1} \color{blue}(x_1 - x_2)^{-1} \color{black}(1 - x_1)^{c_{10} - 1} x_2^{c_{01} - 1}  (x_1 - x_2)^k dx_1 dx_2}{B(c_{11}, c_{10}) B(c_{01}, c_{00})}
\end{align*}
(since $x_1^{c_{11} - 1} (1 - x_2)^{c_{00} - 1} \le x_1^{-1} (1-x_2)^{-1} \le (x_1 - x_2)^{-1}$), at which point the numerator is a Dirichlet integral so that we get
\begin{align*}
    \EE[X^k; X_1 \ge X_2] &\le \frac{\Gamma(c_{01}) \Gamma(c_{10}) \Gamma(k)}{B(c_{11}, c_{10}) B(c_{01}, c_{00}) \Gamma(c_{01} + c_{10} + k)} \\
    &\le \frac{\Gamma(k)}{\Gamma(c_{01} + c_{10} + k)} \frac{\Gamma(c_{11} + c_{10}) \Gamma(c_{01} + c_{00})}{\Gamma(c_{00}) \Gamma(c_{11})}.
\end{align*}
Now observe that the sequence $a_k = k^c \frac{\Gamma(k)}{\Gamma(c + k)}$ converges to $1$ and is decreasing (resp. increasing) if $c \le 1$ (resp. $c \ge 1$), since we can apply Bernoulli's inequality to the numerator of $\frac{a_{k+1}}{a_k} = \frac{(1 + \frac{1}{k})^{c}}{1 + \frac{c}{k}}$. So if $c \le 1$ we can upper bound the sequence by $a_1 = \frac{1}{\Gamma(c + 1)} \le 2$, and otherwise we upper bound by $1$, the limit of the sequence. Plugging this back in yields one of the two terms in the bound, and the other term comes from an analogous calculation for the region $X_1 \le X_2$.
\end{proof}

\begin{proof}[Proof of \cref{curiouslyslowlyweighted}]
Recall that we can express the average chi-square distance to stationarity for a reversible Markov chain using the eigenvalues of the transition matrix via
\[
    \chi_{\text{avg}}^2(s) = \sum_{x \in C_2^n} \pi(x) \chi_x^2(s) = \sum_{\lambda \ne 1} \lambda^{2s},
\]
where the nontrivial eigenvalues $\lambda$ are counted with multiplicity. Since the dynamics of the weighted Burnside process commute with the action of $S_n$ on coordinates, $\chi_x^2(s)$ depends only on the level $|x|$. Furthermore, the smallest total stationary weight $\sum_{|x| = m} \pi(x)$ for the beta-binomial distribution decays polynomially in $n$ for any $\alpha, \beta$. Thus to show that $\chi_x^2(s) \to 0$ for all $x$, it suffices to find $s$ so that $\chi_{\text{avg}}^2(s) = \sum_{\lambda \ne 1} \lambda^{2s}$ decays faster than polynomially in $n$.

But combining \cref{weightedburnsideeigenvectors} and \cref{betamomentbound}, we have that
\begin{align*}
    \chi_{\text{avg}}^2(s) &= \sum_{k = 1}^n \binom{n}{k} \lambda_k^{2s} \\
    &\le \sum_{k = 1}^{\lfloor n/(\log n)^2 \rfloor} \binom{n}{k} \lambda_k^{2s} + \sum_{k = \lfloor n/(\log n)^2 \rfloor + 1}^n 2^n \left(\frac{D_2}{k^{D_1}}\right)^{2s}.
\end{align*}
Setting $s = \lceil (1+\varepsilon)\frac{\log 2}{2D_1}\frac{n}{\log n} \rceil$ is then sufficient for the desired decay. Indeed, the first term can be bounded by upper bounding every $|\lambda_k|$ by $c = \max(|\lambda_1|, \lambda_2)$ (recalling \cref{cannings1}) and every binomial coefficient by $\binom{n}{\lfloor n/(\log n)^2 \rfloor}$, because then the total contribution to the sum is upper bounded by
\[
    \lfloor n/(\log n)^2 \rfloor \binom{n}{\lfloor n/(\log n)^2 \rfloor} c^{\lceil(1+\varepsilon)\frac{\log 2}{D_1}\frac{n}{\log n} \rceil}.
\]
Then Stirling's approximation for the binomial coefficient yields leading exponential term $\exp\left(\frac{2n}{(\log n)^2} \log \log n\right)$, which is of lower order than the $\exp\left(-c' \frac{n}{\log n}\right)$ term. Meanwhile, each of the terms in the second sum decays exponentially because the leading-order term is $n^{-2sD_1} = n^{-(1 + \varepsilon) \log 2 \frac{n}{\log n}} = 2^{-(1+\varepsilon)n}$. So indeed the average chi-square distance to stationarity decays faster than polynomially, and so the chi-square distance from any state decays to zero after this many steps.

\medskip

For the other bound, we will lower bound the chi-square distance to stationarity by a single term. Let $x^{(n)}$ be the state with $\lfloor \frac{n}{2} \rfloor$ zeros followed by $\lceil \frac{n}{2} \rceil$ ones, and let $y^{(n)}$ be its complement (so $\lfloor \frac{n}{2} \rfloor$ ones followed by $\lceil \frac{n}{2} \rceil$ zeros). By expanding out the square in the definition of $\chi_x^2(s)$, we find that
\begin{align*}
    1 + \chi_{x^{(n)}}^2(s) &= \sum_{y \in C_2^n} \frac{K^s(x^{(n)}, y)^2}{\pi(y)} \\
    &= \frac{K^{2s}(x^{(n)}, x^{(n)})}{\pi(x^{(n)})} \\
    &\ge \frac{\max\left(K(x^{(n)}, x^{(n)})^{2s}, K(x^{(n)}, y^{(n)})^s K(y^{(n)}, x^{(n)})^s\right)}{\pi(x^{(n)})}
\end{align*}
where we use reversibility in the middle line since $K^s(x^{(n)}, y) = \frac{K^s(y, x^{(n)})\pi(y)}{\pi(x^{(n)})}$, and where the inequality comes from specifying particular paths of length $2s$ from $x^{(n)}$ to itself. By \cref{closedformweighted}, we have that
\begin{align*}
    K(x^{(n)}, x^{(n)}) &= \frac{(c_{00})_{\lfloor n/2 \rfloor} (c_{11})_{\lceil n/2 \rceil}}{(c_{00} + c_{01})_{\lfloor n/2 \rfloor} (c_{10} + c_{11})_{\lceil n/2 \rceil}} \\
    &= \frac{\Gamma(c_{00} + c_{01}) \Gamma(c_{10} + c_{11})}{\Gamma(c_{00}) \Gamma(c_{11})} \frac{\Gamma(c_{00} + \lfloor n/2 \rfloor)}{\Gamma(c_{00} + c_{01} + \lfloor n/2 \rfloor)} \frac{\Gamma(c_{11} + \lceil n/2 \rceil)}{\Gamma(c_{10} + c_{11} + \lceil n/2 \rceil)},
\end{align*}
and by similar reasoning to the (end of the) proof of \cref{betamomentbound}, this quantity is at least polynomial in $n$ with exponent $-(c_{01} + c_{10})$. By an analogous calculation, $K(x^{(n)}, y^{(n)})$ and $K(y^{(n)}, x^{(n)})$ are each at least polynomial in $n$ with exponent $-(c_{00} + c_{11})$.

On the other hand, we have $\pi(x^{(n)}) \le \frac{1}{\binom{n}{\lfloor n/2 \rfloor}} \le \frac{(n+1)}{2^n}$, which decays at least exponentially. Thus even after $s = \lfloor (1-\varepsilon)\frac{\log 2}{2D_1}\frac{n}{\log n} \rfloor$ steps, we have $\max(K(x^{(n)}, x^{(n)})^{2s}, K(x^{(n)}, y^{(n)})^sK(y^{(n)}, x^{(n)})^s) = 2^{-(1 - \varepsilon + o(1))n}$, and plugging this into our lower bound indeed yields the desired $\chi_x^2(s) \to \infty$.
\end{proof}

\begin{remark}
The reader may observe that the arguments here are very similar to the proof of \cite[Theorem 1.1]{diaconislinram1}, and indeed for binary Burnside we have $D_1 = 1$ and the results essentially agree. The main new intuition here is that while $K(x^{(n)}, x^{(n)})$ is still quite large (polynomial in $n$), the polynomial exponent is worse than for $K(x^{(n)}, y^{(n)})$ and $K(y^{(n)}, x^{(n)})$ when the chain has a higher probability of flipping coordinates than keeping them the same.
\end{remark}

\medskip

Finally, we show a sample calculation analogous to \cite[Theorem 1.1]{diaconislinram2} for convergence from the one-ones state, primarily to demonstrate that the calculations with Hahn polynomial weights do not get substantially more complicated. Recall that the novelty of this result for binary Burnside was that we obtained an upper bound for chi-square distance, independent of $n$, even from a starting state which is not uniform on a level orbit. 

\begin{proposition}\label{onestepresult}
Again consider the reversible weighted Burnside process. Let $e_n = (0, 0, \cdots, 1) \in C_2^n$, and consider the chi-square distance to stationarity starting from $e_n$ after $s$ steps. (This is the same as the chi-square distance for any other state with a single one.) If $s > \frac{c_{10} + c_{11} + 1}{\min(c_{01} + c_{10}, c_{00} + c_{11})}$, then $\chi_{e_n}^2(s)$ is uniformly bounded in $n$. In particular, the weighted Burnside process mixes in a constant number of steps started from the one-ones state (for any fixed error bound $\varepsilon$), since chi-square distance decays by a factor of at least $\max(|\lambda_1|,\lambda_2)^2$ per step.
\end{proposition}

The key idea of this proof is that $f_Q^{m, \ell}$ is zero except on states $x$ with $m \le |x| \le n-m$. Thus, if we want to perform mixing-time analysis started from states with at most $k$ ones, we only need to consider contributions from eigenvectors with $m \le k$; in particular for our result here, we only need to consider $m = 0$ and $m = 1$. But even though the chi-square distance to stationarity depends only on the level $|x|$ of the starting state, the computation of $\chi_x^2(s)$ can vary in complexity because the $f_Q^{m,\ell}$s are \textit{not} invariant under the action of $S_n$, and that's why we calculate using $e_n$ rather than any other $e_j$ (with a $1$ in the $j$th spot). 

\begin{proof}
We will evaluate the formula $\chi_x^2(s) = \sum_{i \ne 0} f_i^2(x) \beta_i^{2s}$ at the state $x = e_n$, using the basis of eigenvectors from \cref{schurweylconstruction} (which is rewritten more explicitly in \cref{schurweylconstruction2}). In this case, the values of our eigenvectors will depend on values of the Hahn polynomials, and \textit{we will normalize} all of the vectors $f_Q^{m, \ell}$ so that $T_{n,m,\ell}(0) = 1$. The necessary facts about the Hahn polynomials can be found in \cite[Section 1.5]{koekoek}, except that we must plug in $\alpha - 1$ and $\beta - 1$ in place of $\alpha, \beta$ because we use a different convention.

\begin{itemize}
\item If $m \ge 2$, then $g_T^{m, i}(e_j) = 0$ for all $j$ (since the $(v_{01} - v_{10})^{\otimes m}$ term automatically guarantees that nonzero entries will have level at least $m$), so $f_T^{m, \ell}(e_j) = 0$ for all $j$ as well. Thus $f_Q^{m, \ell}(e_n) = 0$ for any $\ell$ and any tableau $Q$, since $f_Q^{m, \ell}$ comes from a linear combination of permutations applied to $f_T^{m, \ell}$. 
\item For $m = 0$, the only tableau of shape $(n)$ is the column reading tableau $T$, and $g_T^{0, i}(e_j) = 1$ if $i = 1$ and $0$ otherwise. Thus for all $1 \le \ell \le n$ (we exclude the trivial eigenvector $f_T^{0,0}$), we have (here plugging in the hypergeometric sum definition of the Hahn polynomials)
\begin{align}\label{oneoneseqn1}
    f_T^{0, \ell}(e_n) &= T_{n,0,\ell}(1) \nonumber \\
    &= \sum_{k=0}^n \frac{(-\ell)_k (\ell+\alpha+\beta-1)_k (-1)_k}{(\alpha)_k (-n)_k} \frac{1}{k!} \nonumber \\
    &= 1 - \frac{\ell(\ell+\alpha+\beta-1)}{\alpha n}.
\end{align}
By \cref{schurweylconstruction3}, the normalizing constant for this eigenvector is
\[
    \langle f_T^{0, \ell}, f_T^{0, \ell} \rangle = \sum_{i=0}^{n-2m} T_{n,0,\ell}(i)^2 \mu_{n,0}(i),
\]
and by \cref{krawtchoukandhahn} this sum can be computed from the known normalization of the Hahn polynomials. Since $\mu_{n, 0}(i)$ is exactly the beta-binomial distribution itself, we find that 
\begin{align}\label{oneoneseqn2}
\langle f_T^{0, \ell}, f_T^{0, \ell} \rangle_{\pi} &= \frac{1}{\binom{n}{\ell}} \frac{(\beta)_\ell}{(\alpha)_\ell} \frac{(\alpha + \beta + n)_\ell }{(\alpha + \beta)_{\ell - 1} (\alpha + \beta + 2\ell - 1)}.
\end{align}
\item For $m = 1$, first observe that $g_T^{1, 0}(e_1) = -1$ and $g_T^{1, 0}(e_2) = 1$ are the only nonzero values of $g_T^{1, i}(e_j)$ over all $i, j$. So we find that
\[
    f_T^{1, \ell}(e_j) = T_{n,1,\ell}(0) g_T^{1, 0}(e_j) = \begin{cases} -1 & \text{if }j = 1, \\ 1 & \text{if }j = 2, \\ 0 & \text{otherwise}. \end{cases}
\]
So if the entry in the second row of the tableau $Q$ of shape $(n-1, 1)$ is $a_1$, we must apply the sequence of transpositions $s_2, s_3, \cdots, s_{n-1}$ to get from $T$ to $Q$ to get a nonzero value at $e_n$. That means \textit{only the tableau $Q'$ of shape $(n-1, 1)$ with an $n$ in the second row} contributes here, and we get
\begin{align}\label{oneoneseqn3}
    f_{Q'}^{1, \ell}(e_n) &= 1, \quad f_Q^{1, \ell}(e_n) = 0 \text{ for all other }Q \text{ of shape }(n-1, 1).
\end{align}
The normalizing constant here is calculated similarly: $\mu_{n, 1}(\ell)$ is $\frac{\alpha \beta}{(\alpha + \beta)(\alpha+\beta+1)}$ times the beta-binomial distribution with parameters $(\alpha + 1, \beta + 1)$. Furthermore, $\gamma_{Q'} = \frac{n}{2(n-1)}$ by a telescoping product, so 
\begin{align}\label{oneoneseqn4}
\langle f_{Q'}^{1, \ell}, f_{Q'}^{1, \ell} \rangle_{\pi} = \frac{n}{n-1} &\frac{\alpha \beta}{(\alpha + \beta)(\alpha+\beta+1)} \times \frac{1}{\binom{n-2}{\ell}} \frac{(\beta+1)_\ell}{(\alpha+1)_\ell} \frac{(\alpha + \beta  + n)_\ell }{(\alpha + \beta + 2)_{\ell - 1} (\alpha + \beta + 2\ell + 1)}.
\end{align}
\end{itemize} 

(For $\ell = 0$ specifically, the term $(\alpha + \beta + 2)_{\ell-1}$ is instead $\frac{1}{\alpha + \beta + 1}$.) So now we can just plug in \cref{oneoneseqn1}, \cref{oneoneseqn2}, \cref{oneoneseqn3}, and \cref{oneoneseqn4} into the formula for the chi-square distance 
\[
    \chi_{e_n}^2(s) = \sum_{\ell=1}^n \frac{f_T^{0, \ell}(e_n)^2}{\langle f_T^{0, \ell}, f_T^{0, \ell} \rangle_\pi} \lambda_{\ell}^{2s} + \sum_{\ell=0}^{n-2} \frac{f_{Q'}^{1, \ell}(e_n)^2}{\langle f_{Q'}^{1, \ell}, f_{Q'}^{1, \ell} \rangle_\pi} \lambda_{\ell+1}^{2s}.
\]
By reindexing $\ell \mapsto \ell+1$ in the second sum, we can combine the two into a single summation
\begin{align*}
    \chi_{e_n}^2(s) &= \sum_{\ell=1}^n \frac{\left(1 - \frac{\ell(\ell+\alpha+\beta-1)}{\alpha n}\right)^2}{\frac{1}{\binom{n}{\ell}} \frac{(\beta)_\ell}{(\alpha)_\ell} \frac{(\alpha + \beta + n)_\ell }{(\alpha + \beta)_{\ell - 1} (\alpha + \beta + 2\ell - 1)}}\lambda_{\ell}^{2s} + \sum_{\ell=0}^{n-2} \frac{1}{\frac{n}{n-1} \frac{\alpha \beta}{(\alpha + \beta)(\alpha+\beta+1)} \frac{1}{\binom{n-2}{\ell}} \frac{(\beta+1)_\ell}{(\alpha+1)_\ell} \frac{(\alpha + \beta  + n)_\ell }{(\alpha + \beta + 2)_{\ell - 1} (\alpha + \beta + 2\ell + 1)}} \lambda_{\ell+1}^{2s} \\
    &= \scalebox{.8}{$\displaystyle\sum_{\ell=1}^{n} \frac{(\alpha)_\ell (\alpha + \beta)_{\ell - 1} (\alpha + \beta + 2\ell - 1) \binom{n}{\ell}}{(\beta)_\ell (\alpha + \beta + n)_\ell} \left(\left(1 - \frac{\ell(\ell+\alpha+\beta-1)}{\alpha n}\right)^2+ \frac{(\alpha + \beta + n + \ell - 1)(\ell + \alpha + \beta - 1)\ell(n-\ell)}{n^2\alpha^2} \right)\lambda_{\ell}^{2s}$}.
\end{align*}
We use big-$O$ notation for asymptotics here:
\begin{itemize}
\item The first fraction in the summand is $O(\ell^{2\alpha - 1}) = O(\ell^{2(c_{10} + c_{11}) - 1})$ uniformly in $n$ (with constants depending on the $c_{ij}$s). Indeed, since $\frac{\binom{n}{\ell}}{(\alpha + \beta + n)_\ell} \le \frac{n^\ell/\ell!}{n^\ell}$, it suffices to bound $\frac{(\alpha)_\ell (\alpha + \beta)_{\ell - 1} (\alpha + \beta + 2\ell - 1)}{(\beta)_\ell \ell!}$, and then we can use the asymptotic $(a)_\ell \sim \frac{\ell!\ell^{a-1}}{\Gamma(a)}$ and collect powers of $\ell$. 
\item The parenthetical term simplifies, by expanding out the square, to 
\begin{align*}
    &1 - \frac{2\ell(\ell+\alpha+\beta-1)}{\alpha n} + \frac{\ell(\ell + \alpha + \beta - 1)\left[(\alpha+\beta+n+\ell-1)(n-\ell) + \ell(\ell + \alpha + \beta - 1)\right]}{n^2\alpha^2}\\
    = \,&1 - \frac{2\ell(\ell+\alpha+\beta-1)}{\alpha n} + \frac{\ell(\ell + \alpha + \beta - 1)n(\alpha + \beta + n-1)}{n^2\alpha^2} \\
    = \,&1 - \frac{\ell(\ell+\alpha+\beta-1) (\alpha - \beta - n +1)}{\alpha^2 n},
\end{align*}
so because $\frac{\alpha - \beta - n+1}{\alpha^2 n}$ is uniformly bounded in $n$, this term is $O(\ell^2)$ uniformly in $n$.
\item Finally, by \cref{betamomentbound} we have $\lambda_\ell^{2s} = O(\ell^{-2s\min(c_{00} + c_{11}, c_{01} + c_{10})})$. 
\end{itemize}
Putting all of these bounds together, we see that $\chi_{e_n}^2(s)$ is upper bounded by some constant times the ``$p$-series'' $\sum_{\ell=1}^{\infty} \ell^{2(c_{10} + c_{11}) + 1 - 2s\min(c_{00} + c_{11}, c_{01} + c_{10})}$. So the chi-square distance is uniformly bounded as long as 
\[
    2(c_{10} + c_{11}) + 1 - 2s\min(c_{00} + c_{11}, c_{01} + c_{10}) < -1.
\]
Solving for $s$ yields the desired result.
\end{proof}

\section{Characterization in the binary case and proof of \cref{reversiblec2ncharacterization}}\label{characterizationsection}

In this section, we will essentially show that the special cases for the stationary distribution in \cref{krawtchoukandhahn} (yielding Krawtchouk and Hahn polynomials) are the ``only nontrivial ones.'' Before reading the proof, we encourage reading the discussion below the statement of \cref{reversiblec2ncharacterization}, and in particular consulting \cref{fig:unitsquare} for a useful picture. As we have described in \cref{spectralsection}, the arguments for the binary Burnside process about eigenvalue multiplicities and orthogonal polynomial eigenvectors generalize to all reversible chains; those eigenvectors turn out to be instrumental in the proof of the characterization. 

We will first show the proof for the stationary distributions, and then afterward we will describe the corresponding mixtures. Recall that in the binary case, we use the notation
\[
    K_n = \int_{[0, 1]^2} \begin{bmatrix} 1 - p & p \\ 1 - q & q \end{bmatrix}^{\otimes n} d\nu(p, q)
\]
for $\nu$ a probability measure on $[0, 1]^2$.

\begin{proof}[Proof of characterization of $\pi(x)$ in \cref{reversiblec2ncharacterization}]
Recall that the eigenvalues of $K_n$ are $\lambda_k = \int (q-p)^k d\nu(p, q)$, for $0 \le k \le n$. Assume that case (1) does not hold (that is, $q - p$ is not supported on $\{-1, 0, 1\}$); we then have that for any $k > 2$, 
\[
    |\lambda_k| \le \int |q - p|^k d\nu(p, q) < \int |q - p|^2 d\nu(p, q) = \lambda_2,
\]
and furthermore because $\lambda_i < 1$ for all $i \ge 1$, the stationary distribution $\pi_n$ on the $n$-cube is unique. By consistency of the chains $\{K_n\}$ (and thus exchangeability), this is a mixture of $\text{Ber}(t)^{\otimes n}$ distributions. If $t$ is deterministic, then that is case (2) and we are done. In the remaining case, we will show that $t$ must be Beta-distributed by using the low-degree eigenvectors.

\medskip

\textbf{\underline{Step 1}} (constructing a specific $\lambda_2$-eigenvector): First of all, $t$ must place some positive mass outside $\{0, 1\}$. Indeed, otherwise the stationary distribution on $C_2^2$ would be supported only on $\{00, 11\}$, so the mixture for the dynamics $\nu(p, q)$ would need to be supported on the four corners of the unit square, which is case (1). Thus $\EE[t^2], \EE[t(1-t)]$, and $\EE[(1-t)^2]$ are all positive numbers.

Take any $n \ge 4$ -- we will see why later -- and consider the $\lambda_2$-eigenvector $f_S$ on $C_2^{n+1}$ for the subset $S = \{n, n+1\}$. Explicitly, this eigenvector can be written in terms of the stationary distribution, and thus in terms of $t$, as
\[
    f_{n, n+1} (x) = \begin{cases} \frac{1}{\EE[(1-t)^2]}, & \text{if } (x_n, x_{n+1}) = (0, 0), \\ \frac{1}{\EE[t^2]}, & \text{if } (x_n, x_{n+1}) = (1, 1), \\\frac{-1}{\EE[t(1-t)]}, & \text{if } (x_n, x_{n+1}) = (1, 0) \text{ or }(0, 1). \end{cases}
\]
Since the operations of ``lifting a function from $C_2^n$ to $C_2^{n+1}$'' and ``taking marginal conditional expectation'' are adjoints of each other, super-lumping implies that $K_n$ commutes with lifting, and each $K_n$ is self-adjoint, we have that $K_n$ commutes with conditional expectations as well. \textbf{Define} $w_n(j)$ to be the probability (under this stationary Bernoulli mixture) that $x_{n+1} = 1$, given that $j$ of the first $n$ coordinates are $1$. Thus the conditional expectation of this function on $C_2^n$,
\[
    g(x) = \begin{cases} w_n(|x|) \cdot \frac{-1}{\EE[t(1-t)]} + (1 - w_n(|x|)) \cdot \frac{1}{\EE[(1-t)^2]}, & \text{if } x_n = 0, \\ w_n(|x|) \cdot \frac{1}{\EE[t^2]} + (1 - w_n(|x|)) \cdot \frac{-1}{\EE[t(1-t)]}, & \text{if } x_n = 1,\end{cases}
\]
is also an eigenvector of eigenvalue $\lambda_2$. Since each $f_S(x)$ can be written as a polynomial in the $x_i$s of degree at most $|S|$, and $\lambda_2 \ne \lambda_k$ for any $k > 2$, that means $g$ is a polynomial in $x_1, \cdots, x_n$ of degree at most $2$. 

\medskip

\textbf{\underline{Step 2}} (showing $w_n(j)$ is quadratic):

\begin{itemize}
\item If we fix $x_n = 0$, the resulting polynomial must be symmetric in $x_1, \cdots, x_{n-1}$. Thus it is an at-most-quadratic polynomial in $|x'| = x_1 + \cdots + x_{n-1}$ because powersums are all $x_1 + \cdots + x_{n-1}$ for binary inputs, and it is also equal to 
\[
    \frac{1}{\EE[(1-t)^2]} +  \left(\frac{-1}{\EE[t(1-t)]} +  \frac{-1}{\EE[(1-t)^2]}\right)w_n(|x'|).
\]
Since the coefficient in front of $w_n(|x'|)$ is some nonzero constant, this means $w_n(j)$ agrees with \textit{some} quadratic on $\{0, 1, \cdots, n-1\}$, which are the possible values that $|x'|$ can take.
\item Meanwhile, if we fix $x_n = 1$, again the resulting polynomial is symmetric in $x_1, \cdots, x_{n-1}$ and thus a polynomial in $|x'|$; specifically it will be equal to 
\[
    \frac{-1}{\EE[t(1-t)]} + \left( \frac{1}{\EE[t^2]} + \frac{1}{\EE[t(1-t)]}\right) w_n(|x'| + 1).
\]
By the same reasoning this means $w_n(j)$ agrees with \textit{some} quadratic on $\{1, 2, \cdots, n\}$.
\end{itemize}

Since $n \ge 4$, we have two quadratic functions that agree at $j = 1, 2, 3$, and thus $w_n(j)$ is at most quadratic on all of $\{0, 1, \cdots, n\}$.

\medskip

\textbf{\underline{Step 3}} (showing that $w_n(j)$ is actually affine): the finite difference $h(x_1, \cdots, x_{n-1}) = g((x_1, \cdots, x_{n-1}, 1)) - g((x_1, \cdots, x_{n-1}, 0))$ should be a polynomial of degree at most $1$. But it also has the explicit formula (here still using the notation $|x'| = x_1 + \cdots + x_{n-1}$)
\begin{align*}
    h(x_1, \cdots, x_{n-1}) =\left(\frac{-1}{\EE[t(1-t)]} - \frac{1}{\EE[(1-t)^2]} \right)& + \left( \frac{1}{\EE[t^2]} + \frac{1}{\EE[t(1-t)]}\right) w_n(|x'| + 1) \\
     +& \left(\frac{1}{\EE[t(1-t)]} +  \frac{1}{\EE[(1-t)^2]}\right)w_n(|x'|).
\end{align*}
The coefficients in front of the $w_n$ terms are both positive, so if $w_n$ had a nonzero quadratic coefficient, $h$ would have one as well, contradicting being a polynomial of degree at most $1$. Thus $w_n(j)$ is affine, and from here, we recover the beta distribution for $t$ in a similar spirit to \cite{conjugatepriors}.

\medskip

\textbf{\underline{Step 4}} (extracting the coefficients): So now by its conditional expectation definition, $w_n(j) = aj + b$ is the best-fit line for $(x_1 + \cdots + x_n, x_{n+1})$ when sampling from stationarity on $C_2^{n+1}$. By linear regression, its linear coefficient is (remember we sample by first choosing $t$, then having all $x_i$ be Ber($t$))
\[
    a = \frac{\text{Cov}(x_1 + \cdots + x_n, x_{n+1})}{\text{Var}(x_1 + \cdots + x_n)} = \frac{n \text{Var}(t)}{\EE[nt(1-t)] + \text{Var}(nt)} = \frac{\text{Var}(t)}{\EE[t(1-t)] + n \text{Var}(t)}
\]
by the law of total variance. 

By assumption, we have $\text{Var}(t) > 0$ since we already accounted for the deterministic case. Let $c = \frac{\EE[t(1-t)]}{\text{Var}(t)}$; since $\EE[w_n(j)] = \EE[t]$ and $\EE[j] = n \EE[t]$, we have $b = \EE[w_n(j)] - a \EE[j] = \EE[t] - \frac{n}{c + n} \EE[t] = \frac{c\EE[t]}{c+n}$, and plugging this in yields  
\[
    w_n(j) = \frac{c \EE[t] + j}{c + n}
\]
for all $n \ge 4$. 

\medskip

\textbf{\underline{Step 5}} (getting the beta distribution): The same formula then also holds for $n < 4$, because by exchangeability
\begin{align*}
    w_{n-1}(j) &= \PP(x_{n+1} = 1  | j \text{ of first }(n-1) \text{ coordinates are }1) \\
    &= w_{n-1}(j) w_n(j+1) + (1 - w_{n-1}(j)) w_n(j),
\end{align*}
and rearranging yields 
\[
    w_{n-1}(j) = \frac{w_n(j)}{1 - w_n(j+1) + w_{n}(j)} = \frac{c\EE[t] + j}{c + (n-1)}.
\]
Now that we have the formula for all $n$, observe that
\[
    w_n(n) = \frac{\PP(\text{first }n+1\text{ coordinates all }1)}{\PP(\text{first }n\text{ coordinates all }1)} = \frac{\EE[t^{n+1}]}{\EE[t^n]},
\]
so evaluating these ratios starting from $\EE[t]$ shows that $t$ has all the same moments as a Beta($c\EE[t], c\EE[1-t]$) random variable, which yields case (3) because moments determine a distribution on $[0, 1]$.
\end{proof}

We now turn to the mixture distribution $\nu$ and checking that the conditions are sufficient for reversibility. First, we can address the degenerate case:

\begin{proof}[Proof of characterization of $\nu$ in case (1) of \cref{reversiblec2ncharacterization}]
Since $\nu$ has support only within the diagonal $\{(r, r): r \in [0, 1]\}$ (resampling all coordinates according to a common distribution), $\{(1, 0)\}$ (flipping all coordinates in the string), and $\{(0, 1)\}$ (doing nothing to the string) we can write
\[
    \nu = a \Delta_\ast \mu + b \delta_{(1, 0)} + (1-a-b) \delta_{(0, 1)}
\]
where $\mu$ is a probability measure on $[0, 1]$, $\Delta_\ast$ is its pushforward via the diagonal map $x \mapsto (x, x)$, and $a, b$ are nonnegative real numbers with $a + b \le 1$.

If $a = 0$, then the chain is indeed always reversible (though its stationary distribution is not unique), since the dynamics stay within the starting state and its complement. Similarly, if $b = 0$, the chain is again reversible because either all coordinates do nothing, or they are all independently sampled from the same distribution. And similarly if $a > 0$ but $\mu$ is supported on $\{0, 1\}$, then all steps are either ``go to all-zeros,'' ``go to all-ones,'' ``do nothing,'' or ``flip all coordinates,'' which is again reversible (though the stationary distribution is now supported on only two states).

In the remaining case (with $a, b > 0$ and $\mu$ having positive support outside $\{0, 1\}$), resampling all coordinates according to $\begin{bmatrix} 1 - r & r \\ 1-r & r \end{bmatrix}$ would yield the distribution on $C_2^n$
\[
    \pi_n'(x) = \int(1-r)^{n-|x|} r^{|x|} d\mu(r).
\]
We claim that we must have $\pi_n' = \pi_n$ for any $n \ge 2$. Indeed, for any $x, y$ which are not equal and not complements, we have $\pi_n(x) K_n(x, y) = \pi_n(y) K_n(y, x)$, but the only way to get from $x$ to $y$ or $y$ to $x$ is via the resampling step. Thus actually $\pi_n(x) (a\pi_n'(y)) = \pi_n(y) (a\pi_n'(x))$ implies $\frac{\pi_n}{\pi_n'}$ is constant (we can always get from any string to any other string by flipping one coordinate at a time), and thus $\pi_n' = \pi_n$ because both are probability distributions.

Now if $\overline{x}$ is the complement of $x$, we have
\begin{align*}
\pi_n(x) K_n(x, \overline{x}) &= \pi_n(\overline{x}) K_n(\overline{x}, x) \\
\implies \pi_n(x) \left(a\pi_n(\overline{x}) + b \right) &= \pi_n(\overline{x}) (a\pi_n(x) + b) \\
\implies b\pi_n(x) &= b\pi_n(\overline{x}).
\end{align*}
This means $\pi_n' = \pi_n$ is invariant under complements for all $n \ge 2$, so the (unique, by de Finetti) measure $\mu$ is invariant under $x \mapsto 1-x$ as well, which is exactly saying that $r \stackrel{d}{=} 1-r$. And conversely, any such $\mu$ does lead to a reversible chain because our calculations above imply $\pi_n(x) K_n(x, y) = \pi_n(y) K_n(y, x)$ in all cases.
\end{proof}

Finally, given a binomial or beta-binomial stationary distribution, we can describe the possible set of (reversible, super-lumping) chains with that stationary distribution:

\begin{proof}[Proof of characterization of $\nu$ in cases (2) and (3) of \cref{reversiblec2ncharacterization}]
\textbf{For case (2)}, take one step of the chain on $C_2^2$ started at stationarity. In other words, begin with $(x_1, x_2)$ independent Bernoulli($s$), draw the matrix $M = \begin{bmatrix} 1-p & p \\ 1-q & q \end{bmatrix}$ with $(p, q) \sim \nu$, and then move to $(y_1, y_2)$ by evolving each coordinate independently according to $M$. Because $(y_1, y_2)$ should also be independent Bernoulli($s$),
\[
    s = \PP(y_1 = 1) = \EE_{\nu}\left[(1-s)p + sq\right],
\]
but also by conditional independence on $(p, q)$ we have
\[
    s^2 = \PP((y_1, y_2) = (1, 1)) = \EE_{\nu}\left[((1-s)p + sq)^2\right].
\]
So $(1-s)p + sq$ must be equal to $s$ almost surely, which means exactly that $(p, q)$ has support contained in the line segment $L_s$. And in such a case, reversibility is always guaranteed because for each fixed $(p, q)$ we just have a tensor product of reversible two-state chains.

\medskip

\textbf{For case (3)}, we will need to actually make use of the reversibility assumption. In this case, we can sample from $\pi$ on $C_2^n$ by first choosing $b \sim \text{Beta}(\alpha, \beta)$ and then flipping a $b$-coin for each coordinate. Again, running one step of the chain involves independently sampling $(p, q)$ and then evolving coordinate-by-coordinate. For any two strings $x, y \in C_2^n$, define $n_{ab}$ to be the number of coordinates where $x_i = a$ and $y_i = b$. Then the probability of sampling $x$ from $\pi$ and then $y$ after one step of the chain is 
\[
    \PP((x, y)\text{ sampled}) = \EE_{b,p,q}\left[(1-b)^{n_{00} + n_{01}} b^{n_{10} + n_{11}} (1-p)^{n_{00}} p^{n_{01}} (1-q)^{n_{10}} q^{n_{11}}\right],
\]
which should be the same (by reversibility) as
\[
    \PP((y, x)\text{ sampled}) = \EE_{b,p,q}\left[(1-b)^{n_{00} + n_{10}} b^{n_{01} + n_{11}} (1-p)^{n_{00}} p^{n_{10}} (1-q)^{n_{01}} q^{n_{11}}\right].
\]
Since we can choose $n_{00}, n_{01}, n_{10}, n_{11}$ to be arbitrary nonnegative integers, equality of mixed moments tells us that
\begin{equation}\label{transpositioneqn}
    ((1-b)(1-p), b(1-q), (1-b)p, bq) \stackrel{d}{=} ((1-b)(1-p), (1-b)p, b(1-q), bq).
\end{equation}
In particular, this transposition preserves the product of the first and fourth coordinates, divided by the product of the second and third coordinates, meaning that $(1-p)q = \theta p(1-q)$ for the same $\theta \in [0, \infty]$ before and after transposition. (The products are almost surely not both zero, since $(1-b)p + bq \stackrel{d}{=} b$ is in $(0, 1)$ almost surely so $(p, q)$ is almost surely not $(0, 0)$ or $(1, 1)$.) Thus, we also have this same equality in distribution \textit{if we condition on fixed $\theta$} for almost every $\theta$ (by uniqueness of the regular conditional distribution), which is equivalent to conditioning our measure $\nu$ to lie on a particular curve $C_\theta$. (If we view \cref{transpositioneqn} as invariance of a $2 \times 2$ table under transposition, then this is conditioning under the \textbf{odds ratio} of the contingency table; see in particular \cite[Section 5]{hypermarkov} for a discussion of strong hyper Markov laws and some related constructions.)

\medskip

\textbf{\underline{Case A}}: $\theta \in (0, \infty)$. Again using the equality in distribution, we see that
\begin{align*}
    p = \frac{(1-b)p}{(1-b)p + (1-b)(1-p)} &\stackrel{d}{=} \frac{b(1-q)}{b(1-q) + (1-b)(1-p)} \\
    &= \frac{1}{1 + \frac{1-b}{b} (1 + (\theta - 1)p)}
\end{align*}
by a direct computation. Now that we have eliminated $q$ from the equation, consider the kernel $k(p, p')$ defined by $p' = \frac{1}{1 + \frac{1-b}{b} (1 + (\theta - 1)p)}$ (with $b \sim \text{Beta}(\alpha, \beta)$ independent of $p$). Since $\frac{1-b}{b}$ has positive density on $(0, \infty)$, this kernel has a unique stationary $p$, and we just need to compute it. To do so, solve for
\[
    b = \frac{(1 + (\theta - 1)p)p'}{1 + (\theta - 1)pp'},
\]
which should be Beta($\alpha, \beta$)-distributed for any fixed $p$. Since $b$ is increasing in $p'$, this implies that (letting $f_{\alpha,\beta}$ denote the Beta$(\alpha, \beta)$ density)
\begin{align*}
    k(p, p') &= f_{\alpha, \beta}\left(b\right) \frac{db}{dp'} \\
    &= \frac{\left(\frac{(1 + (\theta - 1)p)p'}{1 + (\theta - 1)pp'}\right)^{\alpha - 1} \left(\frac{1 - p'
    }{1 + (\theta - 1)pp'}\right)^{\beta - 1}}{B(\alpha, \beta)} \cdot \frac{1 + (\theta-1)p}{(1 + (\theta -1)pp')^2} \\
    &= (1 + (\theta - 1)p)^{\alpha} (p')^{\alpha - 1} (1 - p')^{\beta - 1}\cdot (\text{symmetric expression in }p, p').
\end{align*}
So we can set
\[
    \boxed{f_\theta(p) \propto \frac{p^{\alpha - 1} (1-p)^{\beta - 1}}{(1 + (\theta - 1)p)^{\alpha }}},
\]  
which yields reversibility $f_\theta(p) k(p, p') = f_\theta(p') k(p', p)$ and thus identifies the stationary measure for $p$. This density then uniquely determines the measure $\nu_{\theta, \alpha, \beta}$, since $(1-p)q = \theta p(1-q)$ corresponds each $p$ to a unique $q$. And such a density does always yield a reversible chain, because reversibility for $k(p, p')$ implies that \cref{transpositioneqn} holds, which (from the line before that) exactly shows $\pi_n(x) K_n(x, y) = \pi_n(y) K_n(y, x)$.

\medskip

\textbf{\underline{Case B}}: $\theta = 0$ or $\theta = \infty$. These cases correspond to conditioning on the boundary edges of the unit square for $(p, q)$, which is equivalent to conditioning some of the entries of $((1-b)(1-p), (1-b)p, b(1-q), bq)$ to be zero. Thus, we will condition on various parts of the boundary, instead of on $\theta$ itself. 

The point is that in any such case, $b$ is \textit{still} Beta($\alpha, \beta$)-\textit{distributed}, since $b$ is not equal to $0$ or $1$ almost surely and is therefore independent of the conditioning. And furthermore, $b' = (1-b)p + bq$ is Beta($\alpha, \beta$)-distributed before the conditioning, and (recalling \cref{transpositioneqn}) is in fact exactly $b = b(1-q) + bq$ after transposition. Thus conditioning on various parts of the boundary is also conditioning on (possibly different) entries to be zero after transposition, and thus $b'$ is \textit{also still} Beta($\alpha, \beta$)-\textit{distributed}.

\begin{itemize}
    \item If we condition on $p = 0$, then $b' = bq$ but $b$ and $b'$ should each be Beta($\alpha, \beta$)-distributed. This can only occur if $q = 1$ almost surely.
    \item Similarly, if we condition on $q = 1$, then $b' = (1-b)p + b$ can only occur if $p = 0$ almost surely by taking expectations on both sides.
\end{itemize}

Thus, in both sub-cases where $\theta = \infty$, we have a point mass at $(0, 1)$ and that is the distribution $\nu_{\infty,\alpha,\beta}$. 

\begin{itemize}
    \item If we condition on $(p, q) = (1, 0)$, then $b' = 1-b$. This can only be true if the Beta distribution is symmetric around $\frac{1}{2}$, meaning $\alpha = \beta$.
    \item If we condition on $p = 1$, $q \ne 0$, then $b' = (1-b) + bq = 1 - b(1-q)$, which rearranges to $(1-q)b = 1-b'$. Since $b$ and $q$ are independent, we can take moments on both sides and find
    \[
        \EE[(1-q)^k] \EE[b^k] = \EE[(1-b')^k] \implies \EE[(1-q)^k] = \frac{(\beta)_k}{(\alpha)_k},
    \]
    which uniquely determines that $1-q \sim \text{Beta}(\beta, \alpha - \beta)$ and therefore $q \sim \text{Beta}(\alpha - \beta, \beta)$. And indeed this case was only possible if $\alpha > \beta$, since otherwise the left-hand side of $b' = (1-b) + bq$ would have smaller expectation than the right-hand side.
    \item Similarly, if we condition on $q = 0$, $p \ne 1$, then $b' = (1-b)p$ and taking moments on both sides yields 
    \[
        \EE[p^k] \EE[(1-b)^k] = \EE[(b')^k] \implies \EE[p^k] = \frac{(\alpha)_k}{(\beta)_k},
    \]
    so $p \sim \text{Beta}(\alpha, \beta-\alpha)$. And this case could only occur if $\beta > \alpha$, since otherwise the left-hand side of $b' = (1-b)p$ would have larger expectation. 
\end{itemize}

These are exactly the sub-cases where $\theta = 0$, and each corresponds to a different regime of $(\alpha, \beta)$. Thus we have identified the distribution $\nu_{0,\alpha,\beta}$, and it takes a different form for $\alpha < \beta$ (Beta$(\alpha, \beta-\alpha)$ along the bottom edge), $\alpha = \beta$ (point mass at $(1, 0)$), and $\alpha > \beta$ (Beta($\alpha-\beta, \beta$) along the right edge).

In all boundary cases, the laws $\nu_{0,\alpha,\beta}$ and $\nu_{\infty,\alpha,\beta}$ do indeed yield reversible chains as well. $\nu_{\infty}$ is exactly the identity matrix, and for $\nu_{0,\alpha,\beta}$ with $\alpha < \beta$ we have 
\begin{align*}
    ((1-b)(1-p), b(1-q),(1-b)p, bq) &\stackrel{d}{=} ((1-b)(1-p), b, (1-b)p, 0) \\
    &\stackrel{d}{=} (\text{Dirichlet}(\beta-\alpha, \alpha, \alpha), 0)
\end{align*}
so \cref{transpositioneqn} holds (and the other cases $\alpha = \beta$ and $\alpha > \beta$ are similar).

\medskip

Since we have found that there is a unique conditional distribution for almost every $\theta$, $\nu$ must indeed be this particular mixture of the $\nu_{\theta, \alpha, \beta}$s, as desired. 
\end{proof}

Observe that the measures $\nu_{0, \alpha, \beta}$ and $\nu_{\infty, \alpha, \beta}$ can be obtained as weak limits of the measures $\nu_{\theta, \alpha, \beta}$ as $\theta \downarrow 0$ or $\theta \uparrow \infty$, respectively. So in words, this result says that given any particular value of $\frac{1-p}{p} \frac{q}{1-q}$, which can be thought of as a relative ratio between $0 \to 1$ and $1 \to 0$ transitions, the Beta stationary distribution forces a particular mixture which varies smoothly in that ratio.

\begin{remark}
As we've seen in the previous section, weighted binary Burnside (with parameters $c_{01} = c_{10}$ for reversibility) indeed falls into this characterization with a beta-binomial stationary distribution. However, because $(p, q)$ are chosen to be independent Beta random variables, the mixture distribution $\nu$ has support all of $[0, 1]^2$, and in particular it is a weighted average of the different $\nu_{\theta, \alpha, \beta}$s. 

The transition kernel and mixture distribution for weighted binary Burnside also have simpler combinatorial descriptions than those of a particular $\nu_{\theta, \alpha, \beta}$. While it is possible to construct the Markov chains corresponding to a fixed $\theta$, we do not discuss those chains further here and direct the reader again to \cite[Section 5]{hypermarkov} for further motivation.
\end{remark}

We conclude this section by connecting the characterization back to the non-orthogonality of $f_S$ vectors from \cref{cannings2} in the previous section. 

\begin{example}\label{nonorthogonality}
Consider the super-lumping chain defined by sampling $M = \begin{bmatrix} 1 & 0 \\ 1 & 0 \end{bmatrix}$ with probability $1/2$ and $\begin{bmatrix} 1/2 & 1/2 \\ 1/2 & 1/2 \end{bmatrix}$ with probability $1/2$ (this is an example of case (1)), and take $n = 3$. In this case, $f_{S_1}, f_{S_2}$ can indeed be non-orthogonal even for $|S_1| \ne |S_2|$; for example, if $S_1 = \{1\}$ and $S_2 = \{2, 3\}$, we have the right eigenvectors (entries in lexicographic order)
\[
    f_{S_1} = \left(\frac{4}{3}, \frac{4}{3}, \frac{4}{3}, \frac{4}{3}, -4, -4, -4, -4 \right)^T, \quad f_{S_2} = \left(\frac{8}{5}, -8, -8, 8, \frac{8}{5}, -8, -8, 8 \right)^T.
\]
Then $\pi_3 = (\frac{9}{16}, \frac{1}{16}, \frac{1}{16}, \frac{1}{16}, \frac{1}{16}, \frac{1}{16},\frac{1}{16},\frac{1}{16})$, so $\langle f_{S_1}, f_{S_2} \rangle_{\pi_3} = \frac{32}{15} \ne 0$, even though $S_1$ and $S_2$ are subsets of different sizes.
\end{example}

\begin{example}\label{nonorthogonality2}
On the other hand, as long as we are not in case (1) of the characterization, the constraints on the stationary distribution guarantee orthogonality and therefore that the orthogonalization $\Phi_2$ is not necessary. (In particular, this covers the case of reversible weighted binary Burnside.) Because $f_S$ is a polynomial of degree at most $|S|$, it suffices to show that for any $T$ with $|T| < |S|$, we have $\langle f_S, m_T\rangle_{\pi} = 0$ (where $m_T = \prod_{i \in T} x_i$). But
\begin{align*}
\langle f_S, m_T\rangle_{\pi} = \EE_{\pi}\left[f_S m_T \right] = \EE_{\pi}\left[f_S \EE[m_T | x_S]\right].
\end{align*}
Now the conditional expectation $\EE[m_T | x_S]$ is equal to $s^{|T \setminus S|} m_{T \cap S}$ if we are in case (2) with Bernoulli parameter $s$, and it is equal to $\frac{(\alpha + |x_S|)_{|T \setminus S|}}{(\alpha + \beta + |S|)_{|T \setminus S|}}m_{|T \cap S|}$ if we are in case (3) with parameters $(\alpha, \beta)$ (because conditional on seeing $|x_S|$ ones out of $|S|$ observations, the posterior is beta with parameter $(\alpha + |x_S|, \beta + |S| - |x_S|)$ and we want the $|T \setminus S|$th moment). In particular, in either case, $\EE[m_T | x_S]$ is a polynomial of degree at most $|T| < |S|$ only in the variables $\{x_i: i \in S\}$. Now
\begin{align*}
    \EE_{\pi}\left[f_S \EE[m_T | x_S] \right] &= \sum_x (-1)^{|x_S|} \color{blue}\binom{|S|}{|x_S|} \frac{1}{\mu_{|S|}(|x_S|)}\color{black} \EE[m_T | x_S]\color{blue} \pi(x)\color{black} \\
    &= \sum_{x_S} (-1)^{|x_S|} \EE[m_T | x_S] 
\end{align*}
(the blue terms cancel out because super-lumping guarantees $\sum_{y_S = x_S} \pi(y) = \pi_{|S|}(x_S) = \frac{\mu_{|S|}(|x_S|)}{\binom{|S|}{|x_S|}}$). But this last sum is zero, because in any monomial $\EE[m_T | x_S]$ there is some variable $x_i$ with $i \in S$ absent from it, and summing over that makes the sum cancel out.
\end{example}

So indeed in cases (2) and (3), we already have orthogonality for different subset sizes from the start. The converse is also true, and one way to see this is via \textbf{Hoeffding decomposability} for the $x_i$s (see \cite[Theorem 1]{hoeffding}). Indeed, the Hoeffding decomposition for a symmetric statistic on $C_2^n$ is obtained by expanding in exactly our $f_S$ basis, and then different-size-orthogonality implies Hoeffding decomposability by grouping the expansion by values of $|S|$. For binary sequences, this implies the $x_i$ are either iid (binomial) or a P\'olya sequence (beta-binomial). 

\section{Comments and potential generalizations}\label{commentssection}

To conclude the paper, we mention a few miscellaneous thoughts which connect to past results and some potential future work.

\subsection{Constructing a continuous limit}

The paper \cite{diaconiszhong} was the first to diagonalize the orbit chain on $\{0, 1, \cdots, n\}$ for the binary Burnside process, and it also observed (in Section 6) that this lumped chain can be rescaled to a limiting process on $[0, 1]$ as $n \to \infty$. Explicitly, this process encodes the fraction of coordinates which are $1$, and one step starts at $x \in [0, 1]$, samples independent arcsine variables $Z, Z'$, and then moves to $(1 - x)Z' + xZ$. It was also found that the eigenvalues of this continuous state-space chain are the same eigenvalues that appear in the lumped orbit chain.

Observe that $Z', Z$ exactly play the role of $p, q$ in our mixture distribution, and in general for any super-lumping sequence $\{K_n\}$ on $C_2^n$ with mixture distribution $(p, q) \sim \nu$, we can always define a chain on $[0, 1]$ via $x \mapsto (1-x)p + xq$. Even more generally, a similar Markov chain on the $(k-1)$-simplex $\Delta_k$ can be defined for any super-lumping sequence $\{K_n\}$ on $C_k^n$: started from a row vector $x = (x_0, \cdots, x_{k-1})$, which encodes the limiting proportion of coordinates of each value, each step of the Markov chain is $x \mapsto xM$ with $M \sim \nu$.

This perspective is actually what Crane and Lalley use to prove their main results for total variation mixing time. Specifically, observing that the row-stochastic matrix $M$ typically contracts the simplex, \cite[Theorem 5.7]{cranelalley} shows cutoff after $\log n$ steps when the law of $M$ has an $L^p$ density with respect to Lebesgue measure (for some $p > 1$), with the leading-order constant depending on the Lyapunov exponent of the dynamics. \cite[Theorem 1.1 and 1.2]{fengpaguyo2} further obtain a general Gaussian limit profile, as well as per-starting-state bounds depending on the second-largest count (providing a total-variation analog of \cref{onestepresult}). Thus, we see in particular that the ``$\ell^1$ versus $\ell^2$'' story of drastically different mixing times in different metrics holds in general for weighted reversible binary Burnside.

\subsection{Difficulties in generalizing beyond the binary case}

It is natural to ask if the spectral techniques in \cref{spectralsection} and characterization in \cref{characterizationsection} can be applied for $|\mf{X}| > 2$. A similar discussion for the Burnside process on $C_k^n$ can be found in \cite[Section 6.2]{diaconislinram1}, and unfortunately, the mixture representation already demonstrates why a full eigenbasis is easier to obtain in the binary case. The fact that \textit{any} row-stochastic $2 \times 2$ matrix $M$ has the left eigenvector $(1, -1)$ allows for the ``multivariate Cannings'' type argument in \cref{cannings1}, and in particular a simple formula for eigenvalues in terms of the entries of $M$. This means that the eigenvalues can be read off directly from $\nu$.

On the other hand, row-stochastic $k \times k$ matrices no longer all have simultaneous nontrivial eigenvectors. While we do know that super-lumping Markov chains on $C_k^n$ do commute with the action of $S_n$ (meaning that $K_n(\sigma(x), \sigma(y)) = K_n(x, y)$ for all $x, y \in C_k^n$ and $\sigma \in S_n$), and this symmetry and Schur--Weyl duality do imply high eigenvalue multiplicities coming from the dimensions in isotypic components (see the discussion at the end of \cite[Section 6]{diaconislinram2}), expressions for eigenvalues and eigenvectors can no longer be read off as directly. This also makes a similar characterization to \cref{reversiblec2ncharacterization} difficult in general, since we do not have closed-form formulas for low-degree eigenvectors or the same type of guaranteed eigenvalue monotonicity $\lambda_2 \ge |\lambda_3|, |\lambda_4|, \cdots$.

Of course, some aspects of the analysis do apply to general $k$, such as the contraction arguments to get total-variation cutoff in \cite{cranelalley}. And it is always true that eigenvectors of the transition matrix $K_m$ on $C_k^m$ lift to eigenvectors of the transition matrix $K_n$ on $C_k^n$, but we would need a full eigenvector basis for the lumped ``count chain'' (on $\{(x_1, \cdots, x_k): x_i \in \ZZ_{\ge 0}, \sum x_i = n\}$) to make full use of that fact. In particular, the ``multivariate Cannings'' argument used to obtain orthogonal polynomial eigenvectors in \cite{kharezhou} does not directly apply here, even if we work directly on the lumped chain. Indeed, we would require that (if started at a vector of counts $\vec{x}$, and then $\vec{X}$ is the result of counts after one step of the chain) $\EE_{\vec{x}}[\vec{X}^{\vec{d}}] = c \vec{x}^{\vec{d}} + (\text{lower order terms})$, with no other monomial terms of degree exactly $|\vec{d}|$ allowed. Such a statement does not hold for general super-lumping chains, or even for the ordinary Burnside process on $C_k^n$, since we can have other monomial terms of the same highest degree.

\subsection{Similarities to riffle shuffling}

Finally, there may be hope of replacing the product spaces $\mf{X}^n$ with other nested chains of groups, such as the symmetric groups $S_n$, and Jacka and Warren \cite{jackawarren} have studied this in the context of permutations. To give some motivation for this, consider the following:

\begin{fact}
In the inverse GSR riffle shuffle \cite{dovetail}, the evolution of the deck of cards after $k$ shuffles can be described by associating to each card a binary string of $k$ symbols, and then rearranging the cards in ``levels'' by the lexicographic order of the binary strings (and then secondarily by the initial order of the cards). In particular, the relative order of any subset of cards depends only on the binary strings assigned to that subset, not any of the other randomness of the dynamics. Thus, inverse GSR satisfies the following ``modified super-lumping property for $S_n$,'' if we track the chain by letting $\sigma(i)$ be the position of the original $i$th card:
\begin{itemize}
    \item For any permutation $\tau$ and any $\sigma_1, \sigma_2 \in S_n$, we have $K(\sigma_1 \tau, \sigma_2 \tau) = K(\sigma_1, \sigma_2)$. (This is just saying that we have a random walk on the group $S_n$.)
    \item When the $n$-card inverse GSR shuffle $K_n$ is lumped to any subset $S$ of $m$ coordinates, the result is a Markov chain which behaves like the $m$-card inverse GSR shuffle $K_m$, if we perform the projection using \textbf{permutation patterns}. That is, 
    \[
        K_m(\text{pat}_S\sigma, \text{pat}_S\tau) = \sum_{\pi \in S_n: \text{pat}_S\pi = \text{pat}_S \tau} K_n(\sigma, \pi),
    \]
    where $\text{pat}_S\sigma$ is the permutation on $S_m$ which has the same relative order of entries as $\sigma$ on $S$.
\end{itemize}
\end{fact}

The analysis of this chain has some striking similarities to our analysis of reversible super-lumping chains on $C_2^n$. We list a few of the parallels below:
\begin{itemize}
    \item The inverse riffle shuffle chain lumps (via the number of descents of the permutation $\sigma$) to Holte's ``carries matrix'' \cite{holte, holte2} on $\{0, 1, \cdots, n-1\}$, with lumped stationary measure $\tilde{\mu}_n(j) = \frac{1}{n!} A(n, j)$. Similarly, super-lumping chains on $C_2^n$ lump to $\{0, 1, \cdots, n\}$ via the number of ones, with lumped stationary distribution $\mu_n$.
    \item The eigenvalues of the lumped Holte matrix are $\tilde{\lambda}_k = \frac{1}{2^k}$, each of multiplicity $1$. These are the same eigenvalues that appear in the unlumped riffle-shuffle matrix, but with multiplicity equal to the signless Stirling numbers. Similarly, the eigenvalues $\lambda_k = \EE[(q-p)^k]$ of the level-lumped chain, which each appear with multiplicity $1$, also appear in the unlumped hypercube chains with multiplicity $\binom{n}{k}$.
    \item In both cases, the lumped eigenvector for the $k$th eigenvalue is given by a polynomial of degree $k$. This occurs because of a Cannings-type argument -- started at $x$, the expectation of $X^k$ after one step is a polynomial of degree at most $k$ in $x$. \textit{However}, because Holte's carries matrix is not reversible, these polynomials are not actually orthogonal with respect to $\tilde{\mu}_n$. Meanwhile, reversibility guarantees that the polynomial eigenvectors for super-lumping chains are actually the \textit{orthogonal} polynomials for $\mu_n$.
    \item A basis of right eigenvectors for the inverse GSR shuffle is constructed in \cite[Chapter 6]{hopf2} (specifically, by finding a basis of left eigenvectors for the forward shuffle). This basis $\{f_\sigma\}$ is obtained by applying the Eulerian idempotent map to the Lyndon factors of $\sigma$ and then reading off the coefficients. On permutations of length $m$, this Eulerian idempotent map is $e_m = \sum_{\sigma \in S_m} \frac{1}{m}\frac{(-1)^{d(\sigma)}}{\binom{m-1}{d(\sigma)}} \sigma$, where $d(\sigma)$ is the number of descents in $\sigma$. Applying this to a permutation with just a single Lyndon factor (that is, with $1$ at the start), we get an eigenvector for $S_m$ of the form
    \[
        f_\sigma(\tau) = \frac{(-1)^{d(\tau\sigma)}}{m\binom{m-1}{d(\tau\sigma)}}.
    \]
    Observe that this closely mirrors the formulas for the $f_S$ eigenvectors in \cref{cannings2}. From there, any such $\sigma \in S_m$ leads to a corresponding $f_{\sigma'}$ for $\sigma' \in S_n$, by appending $n, n-1, n-2, \cdots, n-m$ to the start. This yields an eigenvector for $S_n$ of the same eigenvalue. 
    
    This is very similar to how for every subset of coordinates $S$, we construct a right eigenvector $f_S$ for the super-lumping chain of varying-degree polynomials, and these eigenvectors form a basis of the functions on $C_2^n$ where we ``lift subsets from smaller $n$.'' However, there are additional details in the riffle-shuffle setting, since permutations can contain multiple Lyndon words. To get a full eigenbasis, we must multiply the eigenfunctions from different Lyndon words together.

    It is worth noting that \cite{hopf2} also constructs \textit{left} eigenvectors in terms of Lyndon words, but that construction is different and gives a basis $\{g_{\sigma}(\tau): \sigma \in S_n\}$ whose entries encode whether it is possible to obtain $\tau$ by starting with the Lyndon words for $\sigma$, permuting trees, and exchanging branches. There, it is also possible to obtain eigenvectors from smaller $n$ by inserting new entries into the permutation and seeing how it affects the Lyndon factors, though we will not elaborate on that here.
\end{itemize}

In \cite{jackawarren}, the modified super-lumping property on $S_n$ is studied through instead considering \textbf{random orderings} of the integers $\ZZ$ which are invariant under increasing relabelings. (Note the similarity to ``invariant under subsequences of coordinates'' in our description of super-lumping.) Their paper describes such orderings as coming from (mixtures of) \textbf{quasi-uniform measures}, or equivalently via paintboxes of disjoint open intervals (see \cite[Section 3]{jackawarren} for many more details). We will point out one particularly interesting connection here: these invariant orderings allow us to perform a consistent shuffling for an infinite deck of cards, where the restriction to any $n$ of the cards yields a Markov chain on $S_n$. And each such quasi-uniform measure $\mu$ corresponds to such a shuffle by the following process (\cite[Proposition 4.5]{jackawarren}):
\begin{itemize}
    \item Let $(X_i, Y_i) \in [0, 1]^2$ be sampled iid from $(\mu, \mu')$, the quasi-uniform measure coupled with its conjugate, and let $U_i$ be iid uniform on $[0, 1]$.
    \item Form the points
    \[
        (U_i, U_iX_i + (1-U_i)Y_i) \in [0, 1]^2.
    \]
    (Here, we are essentially sampling independent points from a \textbf{permuton}, a probability distribution on the unit square with uniform marginals.)
    \item For any $n$ points, the result of the shuffle is exactly the permutation pattern formed by those points (ranking the second coordinates in increasing order of the first coordinate).
\end{itemize}

So there are some clear similarities between the story for consistent $\ZZ$-shuffles and the story for super-lumping chains on $C_2^n$: the mapping $U \mapsto (1-U)Y + UX$ mirrors that of $x \mapsto (1-x)p + xq$, and the result after one step of the Markov chain comes, in both cases, from iid draws conditional on some common randomness. Furthermore, Crane and Lalley describe that super-lumping chains on $C_2^n$ mix rapidly because of contraction of the continuous-state chain, and a similar story to prove rapid mixing for these $\ZZ$-shuffle chains also appears possible by analyzing coupling in the paintbox representation. (In fact, that is exactly the mechanism by which inverse GSR is studied -- the chain mixes as soon as all binary strings assigned to cards are distinct.) We will not pursue this in the present paper, though.

\medskip

With all of this in mind, a more general study of super-lumping may be possible given any sequence of projection maps $G_1 \leftarrow G_2 \leftarrow G_3 \cdots$ for a sequence of growing groups. Perhaps developments in this direction would be best motivated by beginning with a natural example, after which one could ask if the analysis in this paper could be adapted.

\bibliographystyle{bibstyle}
\bibliography{biblio}

\end{document}